\documentclass[11pt,reqno]{amsart}
\usepackage[T1]{fontenc}
\usepackage{lmodern}
\usepackage[a4paper,textwidth=153mm,textheight=241mm,headsep=7mm]{geometry}
\usepackage{mathtools,amssymb,microtype,xcolor}
\definecolor{ink}{RGB}{14,64,92}
\usepackage[colorlinks,linkcolor=ink,citecolor=ink,urlcolor=ink,bookmarksnumbered]{hyperref}
\hypersetup{pdftitle={Gaussian Knot States, Cusp Shapes and the Turaev-Viro Volume Conjecture for Twist Knots},pdfauthor={Honghuai Fang}}
\allowdisplaybreaks[1]
\newtheorem{mainthm}{Theorem}

\newtheorem{thm}{Theorem}[section]
\newtheorem{lem}[thm]{Lemma}
\newtheorem{prop}[thm]{Proposition}
\newtheorem{cor}[thm]{Corollary}
\numberwithin{equation}{section}
\newcommand{\R}{\mathbb R}
\newcommand{\C}{\mathbb C}
\newcommand{\Z}{\mathbb Z}
\newcommand{\HH}{\mathbb H}
\newcommand{\TV}{\operatorname{TV}}
\newcommand{\sech}{\operatorname{sech}}
\newcommand{\ars}{\operatorname{artanh}}
\newcommand{\Li}{\operatorname{Li}}
\newcommand{\dd}{\,\mathrm d}
\renewcommand{\Re}{\operatorname{Re}}
\renewcommand{\Im}{\operatorname{Im}}
\newcommand{\arx}[1]{\href{https://arxiv.org/abs/#1}{arXiv:#1}}

\ExplSyntaxOn
\prop_new:N \g_author_address_prop
\NewDocumentCommand{\corref}{m}
  {\hyperlink{\str_lowercase:n{#1}}{\ensuremath{^{\ast}}}}
\NewDocumentCommand{\affiliation}{m}{
  \prop_gset_from_keyval:Nn \g_author_address_prop {#1}
  \address{
    \prop_item:Nn \g_author_address_prop {organization},~
    \prop_item:Nn \g_author_address_prop {addressline},~
    \prop_item:Nn \g_author_address_prop {city},~
    \prop_item:Nn \g_author_address_prop {state}~
    \prop_item:Nn \g_author_address_prop {postcode},~
    \prop_item:Nn \g_author_address_prop {country}
  }
}
\ExplSyntaxOff

\title[Gaussian knot states and cusp shapes]{Gaussian knot states, cusp shapes and the Turaev--Viro volume conjecture for twist knots}
\author[Honghuai Fang]{Honghuai Fang}
\address{Institute for Theoretical Sciences, Westlake University,
600 Dunyu Road, Xihu District, Hangzhou, Zhejiang 310030, China}
\email{\href{mailto:fanghonghuai@westlake.edu.cn}{fanghonghuai@westlake.edu.cn}}

\date{}
\begin{document}
\begin{abstract}
For every hyperbolic twist knot, the normalized $SO(3)$ knot state at odd level $r$ admits a complex Gaussian approximation uniform in the color. Its parameter is the marked cusp shape. We compute the leading term of the Turaev-Viro invariant of the exterior and prove the Chen-Yang volume conjecture for all twist knots and their finite connected sums. For two hyperbolic twist knot exteriors glued by a fixed map, the invariant of the closed manifold divided by the product of the exterior invariants converges to $\sech(d/2)$, where $d$ is the hyperbolic distance between the cusp shapes in the markings induced by the gluing. Three marked self-gluings recover the cusp shape. For varying gluing matrices $g$, a theta series gives a uniform estimate for pairings of torus states in terms of their Gaussian approximation errors. The normalized invariant is comparable to $\|g\|^{-1}$ for $\|g\|=O(\sqrt r)$. Gluing a knot exterior to its mirror shows that the exponent $1/2$ is sharp.
\end{abstract}
\maketitle

\section{Introduction}

By a theorem of Detcherry, Kalfagianni and Yang \cite[Thm.~1.1]{DKY}, the Turaev--Viro invariant of a knot exterior at odd level $r$ is the squared norm of its knot state, a vector of weighted evaluations of the colored Jones polynomials. For a hyperbolic exterior of volume $V$, the Chen--Yang volume conjecture \cite[Conj.~1.1]{CY} predicts growth of the form $e^{rV/(2\pi)+o(r)}$, and one would like to know which colors contribute to the leading term. Gluing raises a second question. When two exteriors are glued along their boundary tori, the invariant of the resulting closed manifold is the squared modulus of a pairing of the two knot states \cite[Prop.~5.2]{KMW}, so cancellation in this pairing could prevent the growth rates from adding.

Kalfagianni, Marasinghe and Wong \cite[\S6]{KMW} gave a gluing criterion in terms of Gaussian limits of knot states. The point is that, in the limit, the standard generators of $SL_2(\Z)$ act as a cosine transform and as multiplication by a quadratic phase, and both operations preserve Gaussians up to scalars. Our first result, Theorem~\ref{A}, shows that every hyperbolic twist knot $K$ has such a limit; in fact, its knot state admits a Gaussian approximation that is uniform in the color. As $r\to\infty$ with $c/\sqrt r\to x$, the normalized coefficient whose color lies $c$ steps below the highest one tends to $e^{\pi i\tau_K x^2}$, where $\tau_K$ is the marked cusp shape of $K$.

The proof of Theorem~\ref{A} has to keep track of cancellation. The twist parameter $p$ enters the Habiro--Masbaum double sum for $K_p$ only through a phase, so any bound obtained by taking absolute values term by term is independent of $p$, while the volume of $K_p$ is not. For $|p|\ge2$ we instead isolate the dependence on the color in a holomorphic multiplier and apply Poisson summation. Most of the work goes into constructing one contour that serves all contributing colors at once, and we do this by deforming each slice through its own critical point. Since the $p$-dependent term in the second derivative of the reduced phase is purely imaginary, the same strict concavity estimate isolates the geometric saddle for both signs of $p$. The critical value gives the volume of $K_p$, whose exterior is a Dehn filling of the Whitehead link exterior, and the linearized peripheral equations identify the Gaussian parameter in the multiplier with the shape of the unfilled cusp.

Summing over the colors gives the leading term of the invariant of a hyperbolic twist knot exterior, and we deduce the volume conjecture for all twist knots and their finite connected sums (Theorem~\ref{B}). For two hyperbolic twist knot exteriors glued by a fixed map, the growth rates do add. The leading term for the glued manifold is $\sech(d/2)$ times the product of the leading terms for the two exteriors, where $d$ is the hyperbolic distance between the cusp shapes in the markings induced by the gluing (Theorem~\ref{C}). In particular, the leading terms for three marked self-gluings of a single exterior recover its cusp shape. The distance formula still holds when the gluing matrix $g$ varies with $r$, as long as $\|g\|=o(\sqrt r)$. At the scale $\|g\|\asymp\sqrt r$, however, a theta series enters and can change the leading term (Theorem~\ref{D}).

\subsection{Knot states and cusp shapes}
We use Masbaum's convention for twist knots $K_p$ \cite[Fig.~3]{Masbaum}, in which $K_0$ is the unknot, $K_1$ is the left-handed trefoil and $K_{-1}=4_1$ is the figure-eight knot.

Let $E_K=S^3\setminus\operatorname{int}(\nu K)$, where $\nu K$ is a closed tubular neighborhood of $K$. For a compact oriented $3$-manifold $M$ put
\[
 V(M)=v_3\|M,\partial M\|,
\]
where $\|M,\partial M\|$ is the relative simplicial volume and $v_3$ is the volume of the regular ideal hyperbolic tetrahedron. If the interior of $M$ admits a complete hyperbolic metric of finite volume, then $V(M)$ is its volume \cite[Thm.~13.2.2]{Gromov}.

Throughout the paper
\[
 r=2m+1>3,\qquad R=r/2,\qquad \xi=e^{2\pi i/r},\qquad q=\xi^2=e^{2\pi i/R}.
\]
We keep the knots fixed and let $r\to\infty$ through odd integers. Let $J_n(K;q)$ be the reduced colored Jones polynomial of the zero-framed knot, normalized by $J_n(\bigcirc;q)=1$. We use the convention for $q$ in \eqref{habiro}. The unreduced polynomial is $[n]J_n(K;q)$, where $[n]=\sin(2\pi n/r)/\sin(2\pi/r)$. Define
\begin{equation}\label{dky}
 W_n(K)=\frac{2}{\sqrt r}\sin(\pi n/R)J_n(K;q),\qquad
 Q_r(K)=\sum_{n=1}^m |W_n(K)|^2=\TV_r(E_K;\xi).
\end{equation}
We use the $SO(3)$ normalization of $\TV_r$ and drop $\xi$ from the notation. The last equality in \eqref{dky} follows from \cite[Thms.~1.1(2) and 2.9]{DKY}. The factor $2^{\#\text{components}-1}$ there equals one for a knot, and the invariants $\TV_r$ and $\TV'_r$ of \cite{DKY} agree on $E_K$ because $H_2(E_K;\mathbb Z/2)=0$. For a closed manifold $M$ we use $\TV_r(M)=|\operatorname{RT}_r(M;\xi)|^2$ as in \cite[(14)]{KMW}.

For $c=0,\ldots,m-1$ let $I_c=[c/\sqrt r,(c+1)/\sqrt r)$. When $W_m(K)\ne0$ we define the normalized state $f_{r,K}$ and its profile $F_{r,K}$ by
\begin{equation}\label{profiles}
 f_{r,K}(c)=(-1)^c\frac{W_{m-c}(K)}{W_m(K)},\qquad
 F_{r,K}(x)=f_{r,K}(c)\quad (x\in I_c).
\end{equation}
We extend $F_{r,K}$ by zero to the rest of $\R_+=[0,\infty)$. The sign $(-1)^c$ matches the basis of the torus space used in \cite[\S5]{KMW}, as explained in Section~\ref{sec:glue}. For $\Im z\ge0$ put $G_z(x)=e^{\pi i z x^2}$.

Orient the meridian $\mu$ so that $\operatorname{lk}(\mu,K)=1$, and orient the preferred longitude $\lambda$ parallel to $K$. For a hyperbolic knot, the translations by $\mu$ and $\lambda$ on a Euclidean cross-section of the cusp have ratio
\[
 \tau_K=\frac{\text{translation of }\lambda}{\text{translation of }\mu}.
\]
We use the developing coordinate in which $\tau_K\in\HH=\{z\in\C:\Im z>0\}$, and we call $\tau_K$ the (marked) cusp shape of $K$. With this convention the mirror image $\bar K$ has $\tau_{\bar K}=-\overline{\tau_K}$.

\begin{mainthm}\label{A}
For a hyperbolic twist knot $K$ there are $B_K,\kappa>0$ such that
\begin{align}
 |W_m(K)|&=B_K e^{r V(E_K)/(4\pi)}(1+O_K(r^{-1})),\label{top}\\
 f_{r,K}(c)&=e^{\pi i\tau_K c(c+1)/r}
       +O_K\bigl(r^{-1}e^{-\kappa c^2/r}\bigr)
       \qquad(0\le c<m).\label{prof}
\end{align}
In particular $\|F_{r,K}-G_{\tau_K}\|_{L^2(\R_+)}=O_K(r^{-1/2})$.
\end{mainthm}

By \eqref{top}, $W_m(K)\ne0$ for all large $r$, so \eqref{profiles} makes sense. For $K=4_1$ we have $\tau_K=2i\sqrt3$ and $B_K^2=2/\sqrt3$. For $K=K_p$ with $|p|\ge2$, set $N=4p-1$ and let $\eta_\theta$ be the solution of the following equation obtained by continuation from $\eta_0=0$:
\begin{equation}\label{etadef}
 h_0(\eta_\theta)+iN\eta_\theta=i\theta,\qquad
 h_0(\zeta)=\log\cot(\pi/4+\zeta/2),\qquad h_0(0)=0.
\end{equation}
By Lemma~\ref{branch} the continuation exists for $0\le\theta\le2\pi$. With $\eta=\eta_{2\pi}$ and $U=\cos\eta$, the constants in Theorem~\ref{A} are
\begin{equation}\label{constants}
 \tau_{K_p}=2+\frac{2i}{U},\qquad
 B_{K_p}^2=16\left|\frac{U^2(1-U^2)}{1-iNU}\right|.
\end{equation}
Mirroring does not change $B_K$.

\subsection{Volumes and gluings}
For a hyperbolic knot write $y_K=\Im\tau_K$. The factor $1/(2\sqrt{2y_K})$ in \eqref{TVK} below is $\|G_{\tau_K}\|^2_{L^2(\R_+)}$.

\begin{mainthm}\label{B}
Let $K$ be a twist knot or a finite connected sum of twist knots. Then
\begin{equation}\label{volumeLimit}
 \lim_{r\to\infty}\frac{2\pi}{r}\log Q_r(K)=V(E_K).
\end{equation}
If $K$ is a hyperbolic twist knot, then
\begin{equation}\label{TVK}
 Q_r(K)=\frac{B_K^2}{2\sqrt{2y_K}}\sqrt r\,e^{rV(E_K)/(2\pi)}
 \bigl(1+O_K(r^{-1})\bigr).
\end{equation}
\end{mainthm}

Let $\psi:\partial E_{L_1}\to\partial E_{L_2}$ be an orientation-reversing homeomorphism and $M_\psi=E_{L_1}\cup_\psi E_{L_2}$. We write homology classes as column vectors. In the surgery bases $(\mu,\lambda)$, which are the bases used to define the cusp shapes, write
\begin{equation}\label{marking}
 [\psi]_{\rm surg}=\iota g,\qquad \iota=\operatorname{diag}(-1,1),\qquad
 g=\begin{pmatrix}a&b\\c&d\end{pmatrix}\in SL_2(\Z).
\end{equation}
The bases $(-\mu,\lambda)$ are positively oriented for the boundary orientation of the exteriors, and in these bases $\psi$ has matrix $\iota(\iota g)\iota=g\iota$. The group $SL_2(\Z)$ acts on $\HH$ by $gz=(az+b)/(cz+d)$, and $d_{\HH}$ is the distance of the metric $|dz|/\Im z$.

\begin{mainthm}\label{C}
Let $L_1,L_2$ be hyperbolic twist knots, let $\psi$ be fixed, and put $\tau_j=\tau_{L_j}$. Then
\begin{equation}\label{ratio}
 \frac{\TV_r(M_\psi)}{Q_r(L_1)Q_r(L_2)}
 =\sech\!\left(\frac{d_{\HH}\bigl(\tau_2,g(-\overline{\tau_1})\bigr)}2\right)
 +O_{L_1,L_2,g}(r^{-1}).
\end{equation}
Moreover, for every fixed $\psi$
\begin{equation}\label{additive}
 \lim_{r\to\infty}\frac{2\pi}{r}\log\TV_r(M_\psi)
 =V(E_{L_1})+V(E_{L_2})=V(M_\psi).
\end{equation}
Equation~\eqref{additive} also holds when exactly one of $L_1,L_2$ is replaced by a trefoil. In this case the quotient on the left of \eqref{ratio} is asymptotic to a positive constant times $r^{-1/2}$.
\end{mainthm}

The limit in \eqref{ratio} equals $1$ exactly when $g(-\overline{\tau_1})=\tau_2$. For a single exterior, the leading terms of three marked self-gluings determine both coordinates of the cusp shape (Corollary~\ref{recover}).

\subsection{Gluings that vary with the level}
Fix hyperbolic twist knots $L_1,L_2$ with cusp shapes $\tau_1,\tau_2$. Let $M_{\iota g}$ denote the manifold obtained using the gluing matrix $\iota g$ in \eqref{marking}. Put
\[
 \mathcal R_r(g)=\frac{\TV_r(M_{\iota g})}{Q_r(L_1)Q_r(L_2)},\qquad
 d_g=d_{\HH}\bigl(\tau_2,g(-\overline{\tau_1})\bigr).
\]
Write $\|g\|=\max(|a|,|b|,|c|,|d|)$ and $T=\left(\begin{smallmatrix}1&1\\0&1\end{smallmatrix}\right)$.

\begin{mainthm}\label{D}
For every fixed $C>0$,
\[
 \mathcal R_r(g)\asymp_C\|g\|^{-1}\qquad(\|g\|\le C\sqrt r).
\]
If $\|g\|=o(\sqrt r)$, then $\mathcal R_r(g)\sim\sech(d_g/2)$.

For $L_1=K$ and $L_2=\bar K$, put $y=\Im\tau_K$. As $j$ tends to infinity through odd positive integers,
\[
 \frac{\mathcal R_{j^2}(T^j)}{\sech(d_{T^j}/2)}
 \longrightarrow \left(\sum_{\ell\in\Z}e^{-2\pi y\ell^2}\right)^2>1.
\]
For this pair of knots and every $\epsilon>0$, there are two sequences of positive integer pairs $(r,n)$ with $r$ odd, $n/\sqrt r\to\infty$ and $n\le r^{1/2+\epsilon}$ along which $n\mathcal R_r(T^n)$ tends to infinity and to zero, respectively.
\end{mainthm}

Theorem~\ref{moving} gives a quantitative form of the gluing estimate for arbitrary pairs of torus states approximated by Gaussians. At the scale $\|g\|\asymp\sqrt r$ a theta series enters the leading term. For a knot and its mirror glued by $\iota T^n$, the pairing reduces to a one-dimensional sum. At levels $r=\nu n$ and $r=\nu n+1$ the parity of $\nu$ determines its signs (Proposition~\ref{prop:sharp}).

\subsection{Related work and outline of the proof}

Detcherry, Kalfagianni and Yang proved \eqref{volumeLimit} for the figure-eight knot and for knots of zero simplicial volume. They also asked about the exponential growth of the highest color and formulated the simplicial volume conjecture \cite[Thms.~1.6 and 1.8, Question~1.7 and Conj.~5.1]{DKY}. Wong and Au obtained the leading asymptotics for the figure-eight knot \cite[Thms.~7--8]{WA}. For twist knots, Chen and Zhu proved an asymptotic expansion of $J_m(K_p;q)$ for $p\ge6$ \cite[Thm.~1.2]{CZ}, and their work on surgeries along the Whitehead link gives Turaev--Viro asymptotics for $|p|\ge1000$ \cite[Thm.~1.5 and the discussion following it]{CZW}. In the latter work, Theorem~7.5 also treats colors near the highest one under the large-surgery hypothesis. In a related formal setting, Garoufalidis and Wheeler connect the quadratic coefficient of a colored expansion to the cusp-shape equation \cite[\S\S3.2--3.3]{GW}.

Kalfagianni, Marasinghe and Wong established a gluing criterion for complex Gaussian profiles. They proved $L^2$ convergence for the figure-eight knot and treated gluings of its exterior with a second figure-eight exterior or a trefoil exterior \cite[Thm.~6.3 and \S\S7--8]{KMW}. For $K_6$ they tested the Gaussian $e^{-\pi z x^2}$ numerically with $z=2.07653-2.00697i$ \cite[\S9]{KMW}. Theorem~\ref{A} identifies the parameter as $-i\tau_{K_6}$, which agrees with their value to five decimal places. Their criterion and Theorem~\ref{A} imply \eqref{additive} for fixed maps. We use their finite-level torus pairing and trefoil estimates to compute the leading terms in Theorem~\ref{C}.

The proof starts from an exact formula for the change of color. In the cyclotomic expansion, passing from color $m$ to color $m-c$ multiplies each term of the Habiro--Masbaum sum by an explicit factor (Lemma~\ref{mult}). In Section~\ref{sec:real} we keep this factor holomorphic, interpolate the remaining sine factorials exactly, and apply Poisson summation. In Section~\ref{sec:geom} we find the critical point by following the Dehn filling deformation of the Whitehead link exterior as the cone angle increases from $0$ to $2\pi$. Differentiating the peripheral equations at the end of this path gives the cusp shape.

The main estimate is in Section~\ref{sec:contour}. We deform the domain of integration so that each slice in the first variable passes through its own critical point. At each fixed imaginary height, the real part of the reduced phase is strictly concave in the remaining real variable because the $p$-dependent term in its second derivative is purely imaginary. Where the height varies, convexity in the height bounds the phase by its values at the two endpoint heights. This locates the global maximum and controls the other Fourier modes for both signs of $p$. Section~\ref{sec:fig} proves Theorems~\ref{A} and~\ref{B}. The figure-eight knot needs a separate argument there, because its sum has a second maximum whose contribution cancels.

In Section~\ref{sec:glue} we periodize the Gaussian samples so that the action of $SL_2(\Z)$ on them is exact. For fixed maps the pairing reduces to a Gaussian integral. For varying maps we use Poisson summation to express it as a two-dimensional theta series. When $\|g\|=O(\sqrt r)$, an area estimate shows that the terms off a single lattice line have exponentially small sum. On that line the Jacobi triple product gives a uniform lower bound. A second Poisson summation for powers of $T$ gives the two sequences in Theorem~\ref{D}.

\subsection*{Declaration of generative AI use}
The two sequences of odd levels in Proposition~\ref{prop:sharp}, which show that the square-root scale in Theorem~\ref{D} is sharp, were found by GPT-6.3 Astra (OpenAI). The author has checked all arguments in this paper and takes full responsibility for its content.

\section{From the colored Jones polynomial to oscillatory integrals}\label{sec:real}

\subsection{Changing the color}
In Sections~\ref{sec:real}--\ref{sec:contour} we fix $p$ with $|p|\ge2$, and constants in estimates may depend on $p$. Put $\{j\}=2i\sin(\pi j/R)$ and $\{j\}!=\prod_{d=1}^j\{d\}$, where empty products are one, and write $J_n=J_n(K_p;q)$ for $1\le n\le m$. The expansion of \cite[Thm.~5.1]{Masbaum}, in the form of \cite[Prop.~2.2, (2.9)]{CZ}, reads
\begin{equation}\label{habiro}
 J_n=\sum_{0\le l\le k<n}(-1)^l q^{k(k+3)/4+p l(l+1)}
 \frac{\{k\}!\{2l+1\}}{\{k+l+1\}!\{k-l\}!}
 \prod_{d=1}^k\{n+d\}\{n-d\}.
\end{equation}
Here $q^\gamma=\exp(2\pi i\gamma/R)$. All factorial indices are less than $r$, so no denominator vanishes. We use the variables
\[
 t=(k+1/2)/R,\quad s=(l+1/2)/R,\quad
 a=1-t,\quad b=s-1/2,\quad h=1/R,\quad \alpha=n/R.
\]

We call a summand of \eqref{habiro} multiplied by $\sin(\pi n/R)$ a weighted summand. It depends on $n$ only through
\[
 D_n(k)=\sin(\pi n/R)\prod_{d=1}^k\{n+d\}\{n-d\}.
\]
This product vanishes for $k\ge n$, so for every $n\le m$ we may sum over $0\le l\le k<m$. For integers $0\le c<m$ put
\begin{equation}\label{product}
 P_c(t)=\prod_{j=1}^c\frac{\sin\pi(t+jh)}{\sin\pi(t-jh)}.
\end{equation}
At the nodes $t=(k+1/2)/R$, the product in \eqref{product} is the sine quotient used for the figure-eight knot in the proof of \cite[Lemma~7.6]{KMW}. We use its holomorphic extension as a multiplier in the two-variable sum.
\begin{lem}\label{mult}
For each $(k,l)$, the weighted summand at $n=m-c$ is $(-1)^c P_c(t)$ times the weighted summand at $n=m$. On each compact subset of $1/2<\Re t<1$ there is $\kappa>0$ such that, for $0\le c\le R/2$ and each fixed integer $d\ge0$,
\begin{equation}\label{der}
 |P_c^{(d)}(t)|\le C_d e^{-\kappa c^2/R}.
\end{equation}
On the same compact set, for $0\le c\le R^{3/5}$,
\begin{equation}\label{expand}
 P_c(t)=\exp\left(\pi\cot(\pi t)c(c+1)/R+O(c^4/R^3)\right).
\end{equation}
\end{lem}
\begin{proof}
Writing the product as a quotient of factorials gives
\[
 D_n(k)=\frac{\{n+k\}!}{2i\{n-k-1\}!},\qquad
 \frac{D_{n-1}(k)}{D_n(k)}=\frac{\{n-k-1\}}{\{n+k\}}
 \quad(n>k).
\]
At $n=k+1$ the ratio is zero, since $D_k(k)=0$ directly from the product (with $D_0(0)=0$ by the same formula). Substituting $n=m-j+1$ turns the ratio into
\[
 \frac{\sin\pi(1-t-jh)}{\sin\pi(1+t-jh)}
 =-\frac{\sin\pi(t+jh)}{\sin\pi(t-jh)} .
\]
Taking the product over $j=1,\ldots,c$ gives the first claim. No denominator vanishes, since $R(t-jh)=k+1/2-j$ is a nonzero half-integer of absolute value less than $R$. The first vanishing factor occurs at $j=m-k$, and from then on both sides are zero.

For $t=x+iY$ we have
\[
 |\sin\pi(t+u)|^2-|\sin\pi(t-u)|^2
 =\sin(2\pi x)\sin(2\pi u).
\]
Since $\sin(2\pi x)<0$, every factor in \eqref{product} with $u=jh\le1/2$ has modulus at most one. For $j\le\min(c,\lfloor R/4\rfloor)$ its squared modulus is at most $1-\epsilon j/R$, by compactness and $\sin(2\pi j/R)\ge4j/R$. Summing the logarithms and applying Cauchy's estimates on slightly larger compact sets gives \eqref{der}. Finally, $\log\sin\pi(t+jh)-\log\sin\pi(t-jh)=2\pi jh\cot(\pi t)+O((j/R)^3)$, and summation over $j$ proves \eqref{expand}.
\end{proof}

\subsection{An exponential bound away from the maximum}
We use the odd, one-periodic Lobachevsky function
\[
 \Lambda(x)=-\int_0^x\log|2\sin\pi v|\dd v .
\]
On the strip $0<\Re z<1$ it extends holomorphically, with $\Lambda(1/2)=0$ and $\Lambda'(z)=-\log(2\sin\pi z)$, where the logarithm is real on $(0,1)$. Define
\begin{align}
 \mathcal T&=\{(a,b):0<a<1/2,\ a+|b|<1/2\},\qquad
 u_\pm=1/2-a\pm b,\notag\\
 \phi(a,b)&=3\Lambda(a)+\Lambda(u_+)+\Lambda(u_-).\label{fdef}
\end{align}
We shall localize the sum to the polygon
\begin{equation}\label{polygon}
 \mathcal P=\{(a,b)\in\mathcal T:a>0.06\},\qquad \sigma_0=0.444.
\end{equation}
Lemma~\ref{cut} bounds the exponential rate of the discarded terms strictly below $\sigma_0$. By Proposition~\ref{volume} the main term has rate $V(E_{K_p})/(2\pi)>\sigma_0$.

\begin{lem}\label{elementary}
For $H(z)=\Lambda(z)+2\Lambda(1/2-z)$ we have
\begin{equation}\label{small}
 \max_{0\le z\le 1/2} H(z)<0.444,\quad
 \phi(0.06,0)<0.440,\quad
 0.58304<4\Lambda(1/4)<0.58320.
\end{equation}
\end{lem}
\begin{proof}
Integrating the logarithm of Euler's product for $\sin\pi t$ termwise gives, for $0<t<1/2$,
\[
 \Lambda(t)=t(1-\log(2\pi t))+
 \sum_{j\ge1}\frac{\zeta(2j)t^{2j+1}}{j(2j+1)}.
\]
Put $D(t)=t(1-\log(2\pi t))+\pi^2 t^3/18$. Since $1<\zeta(2j)\le\zeta(4)=\pi^4/90<1.1$ for $j\ge2$, we get
\begin{equation}\label{eulerbound}
 D(t)+\frac{t^5}{10}<\Lambda(t)<D(t)+\frac{0.11\,t^5}{1-t^2}.
\end{equation}
The following table lists the bounds we need.
\[
\begin{array}{c@{\qquad}c@{\qquad}c}
 t & \text{bound on }\log(2\pi t) & \text{consequence of \eqref{eulerbound}}\\ \hline
 0.06 & >-0.976 &\Lambda(t)<0.11870\\
 0.215 & >0.3007 &\Lambda(t)<0.15587\\
 1/4 & (0.45157,0.45160) &0.14576<\Lambda(t)<0.14580\\
 0.285 & >0.5825 &\Lambda(t)<0.13193
\end{array}
\]
Here we used $3.14159<\pi<3.14160$, which follows from $\pi=16\arctan(1/5)-4\arctan(1/239)$ by truncating the two alternating series after the powers nine and three, respectively. For the logarithms we multiply the argument by a power of two to bring it into $[1,2]$, compute $\log 2$ in the same way, and use, for $d=(v-1)/(v+1)$ and $1\le v\le2$,
\[
 0\le\log v-2\left(d+\frac{d^3}{3}+\frac{d^5}{5}
                 +\frac{d^7}{7}+\frac{d^9}{9}\right)
 \le\frac{2d^{11}}{11(1-d^2)}\le\frac{9}{44\cdot 3^{11}}.
\]
For example, for $t=0.06$ we apply this to $v=0.48\pi$ and subtract $2\log 2$. The other three arguments already lie in $[1,2]$.

Next, $H''(z)=-\pi(\cot\pi z+2\tan\pi z)<-8$. At $z_0=0.285$, truncating the sine series after degrees seven and nine gives $0.780<\sin(\pi z_0)<0.781$, so
$|H'(z_0)|=|\log(2\cos^2(\pi z_0)/\sin(\pi z_0))|<0.01$.
By the bound on $H''$, $H(z)\le H(z_0)+H'(z_0)(z-z_0)-4(z-z_0)^2$, and therefore
\[
 \max H\le H(z_0)+H'(z_0)^2/16
 <0.13193+2(0.15587)+0.01^2/16<0.444.
\]
Finally, $\Lambda(0.44)\le0.06\log2$ because $\Lambda(1/2)=0$ and $\Lambda'\ge-\log2$ on $(0,1)$, so $\phi(0.06,0)<3(0.11870)+0.12(0.694)<0.440$. The third assertion is the row $t=1/4$ of the table.
\end{proof}

For $0\le s\le t\le\alpha\le1$ put
\[
 v_\alpha=\Lambda(t+s)+\Lambda(t-s)-\Lambda(t)
             -\Lambda(t+\alpha)-\Lambda(t-\alpha).
\]
\begin{lem}\label{cut}
Each weighted summand is $O(R^C e^{R v_\alpha})$ with an absolute constant $C$. On $\mathcal T$ we have $v_\alpha\le \phi(a,b)$. There is $\epsilon>0$ such that $v_\alpha\le\sigma_0-\epsilon$ outside $\mathcal P$ and on a sufficiently thin collar of $\partial\mathcal P$ inside $\mathcal P$. If $c>R/2$, this bound holds for all terms of the sum.
\end{lem}
\begin{proof}
For $0\le j<r$ we have $\log|\{j\}!|=-R\Lambda(j/R)+O(\log R)$. To see this, compare $\sum_{d\le j}\log|2\sin(\pi d/R)|$ with the corresponding integral, splitting the range at the zeros and extrema of $|\sin|$. On each monotone piece the upper and lower Riemann sums differ by $O(\log R)$ once the cells next to the zeros are removed. These cells contribute $O(\log R)$ both to the integral and to the sum, because a nonzero sample point has distance at least $1/(2R)$ from the integers. The same estimate holds after shifting $j$ by a bounded amount. Applying it to \eqref{habiro} gives the first claim.

For a nonzero summand we have $0\le s\le t\le\alpha\le1$. Away from the zeros of the sines,
\[
 \partial_s v_\alpha=\log\left|\frac{\sin\pi(t-s)}{\sin\pi(t+s)}\right|,
 \qquad
 \partial_\alpha v_\alpha=\log\left|\frac{\sin\pi(t+\alpha)}{\sin\pi(t-\alpha)}\right|.
\]
The identity for $|\sin\pi(t+u)|^2-|\sin\pi(t-u)|^2$ in the proof of Lemma~\ref{mult} gives the signs of these derivatives wherever they exist, and $v_\alpha$ is continuous.

If $t\le1/2$, the maximum over $(s,\alpha)$ is attained at $(0,1/2)$ and equals $H(t)$. If $t>1/2$, the maximum over $\alpha$ is attained at $\alpha=1$, and $\Lambda(t+s)+\Lambda(t-s)$ increases in $s$ up to $s=1/2$ and decreases afterwards. Hence for $s\le1-t$, and also for $s=t$,
\[
 v_\alpha\le\Lambda(2t)-3\Lambda(t)=H(1-t),
\]
where we used the duplication formula $\Lambda(2t)=2\Lambda(t)+2\Lambda(t+1/2)$ (differentiate both sides). For $1/2<t<1$ the remaining range $1-t<s<t$ is exactly $\mathcal T$ in the coordinates $(a,b)$, and there $v_1=\phi(a,b)$ by periodicity. At $t=1$ we have $v_1=0$.

In $\mathcal T$, $\phi$ decreases in $|b|$, and $\phi(a,0)$ increases for $0<a\le0.06$ because $4\cos^2\pi a>(2\sin\pi a)^3$. Together with Lemma~\ref{elementary} this gives the bound outside $\mathcal P$, and by continuity it extends to a thin collar. Finally, $c>R/2$ implies $t<1/2$, where $v_\alpha\le H(t)$.
\end{proof}

\subsection{Exact interpolation of the sine products}
Set $S_R(j)=\prod_{d=1}^j2\sin(\pi d/R)$ for $0\le j\le m$. Near $(a,b)=(1/4,0)$ the terms of \eqref{habiro} have size $e^{R\phi+O(\log R)}$ with $\phi(1/4,0)=5\Lambda(1/4)$. The sum has exponential rate $\sigma_p\le4\Lambda(1/4)$, as computed in Section~\ref{sec:geom}. To retain this cancellation under contour deformation, we interpolate the products $S_R(j)$ by a holomorphic function that agrees with them at every node.

On $-h/2<\Re z<1+h/2$ define
\[
 \mathcal L_R(z)=R(z-1/2)\log 2-
 \int_0^\infty\left(\frac{\sinh((z-1/2)u)}{2\sinh(u/(2R))}
       -R(z-1/2)\right)\frac{\dd u}{u\sinh(u/2)} .
\]
Equivalently, in the convention of \cite[Props.~4.25 and 4.28]{Kopp},
$e^{\mathcal L_R(z)}=\operatorname{Sin}_2(z+h/2;1,h)^{-1}$.
Indeed, the two integral formulas agree by
$\int_0^\infty(\sinh(u/2)^{-1}-2/u)\,du/u=-\log 2$,
which follows from the Frullani identity below with $s=2$.
\begin{lem}\label{interp}
We have $\mathcal L_R(1-z)=-\mathcal L_R(z)$, and on $0<\Re z<1$,
\begin{align*}
 \mathcal L_R(z+h/2)-\mathcal L_R(z-h/2)&=\log(2\sin\pi z),\\
 \mathcal L_R(z)&=-R\Lambda(z)+O(R^{-1}).
\end{align*}
The asymptotic formula holds with any fixed number of derivatives, uniformly on compact sets. Moreover
\begin{equation}\label{intereq}
 S_R(j)=\sqrt R\, e^{\mathcal L_R((j+1/2)h)}.
\end{equation}
\end{lem}
\begin{proof}
The subtracted term makes the integrand bounded near $u=0$, and in the strip $-h/2<\Re z<1+h/2$ the integrand decays exponentially as $u\to\infty$. Since the integrand is odd in $z-1/2$, we have $\mathcal L_R(1-z)=-\mathcal L_R(z)$. Taking the central difference, we get
\[
 \mathcal L_R(z+h/2)-\mathcal L_R(z-h/2)=\log2-\int_0^\infty
 \frac{\cosh((z-1/2)u)-1}{u\sinh(u/2)}\dd u.
\]
The derivative of the right side is
\[
 -\int_0^\infty\frac{\sinh((z-1/2)u)}{\sinh(u/2)}\dd u
 =\sum_{n\ge0}\left(\frac1{n+z}-\frac1{n+1-z}\right)=\pi\cot\pi z.
\]
Since the central difference equals $\log 2$ at $z=1/2$, this proves the difference equation. For the asymptotic formula, put $v=u/R$ in the factor $1/(2\sinh(u/(2R)))$ of the defining integral and replace $1/(2\sinh(v/2))$ by $1/v$. The difference is $O(v)$ for $v>0$, so on compact subsets of $0<\Re z<1$ this changes $\mathcal L_R(z)$ by at most a constant times $R^{-1}$ times the finite integral
\[
 \int_0^\infty\frac{|\sinh((z-1/2)u)|}{\sinh(u/2)}\dd u .
\]
After the replacement, $\mathcal L_R$ becomes $R$ times a function that vanishes at $z=1/2$ and, by the computation above, has derivative $\log(2\sin\pi z)$. Hence the function is $-\Lambda(z)$. The estimates for derivatives follow by holomorphy.

It remains to compute $\mathcal L_R(h/2)$. Set $D(u)=\coth(u/2)-2/u$. For $s>0$ we have the Frullani integral
\[
 \int_0^\infty\bigl(D(u)-D(u/s)\bigr)\frac{\dd u}{u}=\log s .
\]
Indeed, on $[\epsilon,L]$ the substitution $u\mapsto su$ in the second term leaves the integrals of $D(u)/u$ over $[L/s,L]$ and $[\epsilon/s,\epsilon]$, with opposite signs, and $D(0+)=0$, $D(+\infty)=1$. Using $1/\sinh(u/2)=\coth(u/4)-\coth(u/2)$, we obtain
\begin{align*}
 2\mathcal L_R(h/2)
 &=(1-R)\log2-\int_0^\infty\Bigl[D(u)-D(u/R)\\
 &\hspace{43mm} +(1-R)\bigl(D(u)-D(u/2)\bigr)\Bigr]\frac{\dd u}{u}\\
 &=(1-R)\log2-\log R-(1-R)\log2=-\log R .
\end{align*}
Thus $\sqrt R\,e^{\mathcal L_R(h/2)}=1=S_R(0)$, and \eqref{intereq} follows from the difference equation by induction on $j$.
\end{proof}

\subsection{A phase independent of color}
Take a real smooth cutoff $\chi$ that is even in $b$, has compact support in $\mathcal P$, and equals one outside the collar of Lemma~\ref{cut}. We fix its width in Section~\ref{sec:contour}. On the support of $\chi$ we have $t+s>1$, that is, $k+l+1>m$. Since multiplication by two permutes the nonzero residues modulo $r$, the product over the nontrivial $r$th roots of unity gives $S_R(m)=\sqrt r$. For $m<j<r$,
\[
 |\{j\}!|=r/S_R(2m-j),\qquad
 \operatorname{sgn}\prod_{d=1}^j2\sin(\pi d/R)=(-1)^{j-m}.
\]
In a weighted summand at $n=m$ we factor out $\sin(2\pi s)$ and the phase. The remaining positive quotient is
\[
 \frac{S_R(k)S_R(2m-k-l-1)}{S_R(k-l)S_R(m-k)S_R(m-k-1)}
 = R^{-1/2}\exp(R\phi+E_R).
\]
Here we used $D_m(k)=r/(2S_R(m-k)S_R(m-k-1))$, which follows from the two formulas above. The arguments $(j+1/2)h$ for $j=k,\,2m-k-l-1,\,k-l$ are $1-a,\,1-u_+-h/2,\,u_-+h/2$, respectively, and those for $j=m-k$ and $m-k-1$ are $a\pm h/2$. Lemma~\ref{interp} therefore gives
\begin{align*}
 R\phi+E_R={}&-\mathcal L_R(a)-\mathcal L_R(a+h/2)-\mathcal L_R(a-h/2)\\
          &-\mathcal L_R(u_++h/2)-\mathcal L_R(u_-+h/2),\\
 E_R={}&-\tfrac12\log(2\sin\pi u_+)-\tfrac12\log(2\sin\pi u_-)+O(R^{-1}).
\end{align*}
In particular $E_R$ is even in $b$, and the estimate for $E_R$ holds, with holomorphic error, uniformly on compact sets of complex $(a,b)$ with $(\Re a,\Re b)\in\mathcal T$.

The signs of the sine products and the powers of $i$ in \eqref{habiro} contribute $(-1)^{k+l+1-m}i^{-k}$. Including $(-1)^l$ gives $(-1)^{1-m}i^k$. We multiply $i^k q^{k(k+3)/4+pl(l+1)}$ by $e^{-2\pi i(k+pl)}=1$ and substitute $k=Rt-1/2$, $l=Rs-1/2$. The part of the exponent that depends on $(a,b)$ gives
\begin{equation}\label{phase}
 \Phi=\phi+i\pi(a^2/2+a/2+2pb^2),\qquad
 H_R=e^{i\pi t+E_R}\sin(2\pi s).
\end{equation}
Thus $\Phi$ is even and $H_R$ is odd in $b$. The remaining constant is
\[
 \omega_{r,p}=(-1)^{1-m}\exp\!\left(i\pi\left[-R(1+p/2)+p+\frac34-\frac{5+4p}{8R}\right]\right).
\]
Here we used $k(k+3)=R^2t^2+2Rt-5/4$ and $l(l+1)=R^2s^2-1/4$. In the new coordinates the lattice is
\[
 \mathcal X_R=\{(a,b):Ra\in\Z,\ Rb\in\Z+\delta\},\qquad \delta=1/2-R/2 .
\]
For large $R$, all lattice points in the support of $\chi$ satisfy $0\le l\le k<m$. By Lemma~\ref{mult} the same lattice serves for every color, at the cost of the factor $(-1)^cP_c(1-a)$. The remaining $O(R^2)$ terms are controlled by Lemma~\ref{cut}, and we obtain, for $c\le R/2$ and some $\epsilon>0$,
\begin{equation}\label{sum}
 \sin(\pi n/R)J_n=\frac{(-1)^c\omega_{r,p}}{\sqrt R}
 \sum_{(a,b)\in\mathcal X_R\cap\mathcal P}\chi H_R P_c(1-a)e^{R\Phi}
 +O\bigl(e^{R(\sigma_0-\epsilon)}\bigr).
\end{equation}

We normalize the Fourier transform by the kernel $e^{-2\pi i x\cdot\xi'}$. Poisson summation then writes the lattice sum in \eqref{sum} as $R^2\sum_{j,\nu\in\Z}e^{2\pi i\nu\delta} I_{j,\nu}$, where
\begin{equation}\label{poisson}
 I_{j,\nu}=\int_{\mathcal P}\chi H_R P_c(1-a)e^{R\Phi_{j,\nu}}\dd a\dd b,
 \qquad \Phi_{j,\nu}=\Phi-2\pi i(ja+\nu b).
\end{equation}
The reflection $b\mapsto-b$ gives $I_{j,-\nu}=-I_{j,\nu}$, and in particular $I_{j,0}=0$. Since $\delta=1/4-m/2$, the frequencies $\nu=\pm1$ together contribute
\[
 e^{2\pi i\delta}I_{j,1}+e^{-2\pi i\delta}I_{j,-1}
 =2i\sin(2\pi\delta) I_{j,1}=2i(-1)^m I_{j,1}.
\]

\section{The critical point and the marked cusp}\label{sec:geom}

\subsection{Solving the critical equations}
For $0\le\theta\le2\pi$ put $\Phi^\theta(a,b)=\Phi(a,b)-i\theta b$, so that $\Phi^{2\pi}=\Phi_{0,1}$. We first solve the critical equation in $a$ for a complex second coordinate $\beta$. Put
\begin{equation}\label{asol}
 \beta=(x-iy)/\pi,\quad
 w(\beta)=1-2i\cos(\pi\beta),\quad
 \mathfrak a(\beta)=-\frac{\log w(\beta)}{2\pi i},\quad
 A(x,y)=\log|w(\beta)|.
\end{equation}
Here $\log$ is the principal branch. In the region of the next lemma, $w$ lies in the fourth quadrant.

\begin{lem}\label{strip}
For $|x|\le0.95$ and $0\le y\le0.152$ we have
\begin{align}
 0.70<2\pi\Re \mathfrak a(\beta)<1.23,\qquad
 &(\Re \mathfrak a(\beta),\Re\beta)\in\mathcal P,\label{projection}\\
 0.28<A(x,y)<0.82,\qquad
 & A(x,y)>0.42\quad\text{if }x\ge0.\label{Aheight}
\end{align}
If $\beta$ is real and $|\beta|<1/2$, then $(\Re \mathfrak a(\beta),\beta)\in\mathcal T$.
\end{lem}
\begin{proof}
Here $w=1+2\sin x\sinh y-2i\cos x\cosh y$. We use $\cos(0.95)>0.58$, $\sin(0.95)<0.82$, $\sinh(0.152)<0.153$ and $\cosh(0.152)<1.012$. Then $\Re w>0$, and
\[
 \tan(0.70)<\frac{2(0.58)}{1+2(0.82)(0.153)}
 \le\frac{-\Im w}{\Re w}
 \le\frac{2(1.012)}{1-2(0.82)(0.153)}<\tan(1.23).
\]
Since $1.23+2(0.95)<\pi$, this proves \eqref{projection}. For \eqref{Aheight} we use
\[
 |w|^2=1+4\cos^2 x+4\sinh^2 y+4\sin x\sinh y
      =5\cosh^2y-(2\sin x-\sinh y)^2 .
\]
This gives the upper bound $|w|^2\le5(1.012)^2<e^{1.64}$ and the lower bound $|w|^2\ge1+4(0.58)^2-4(0.82)(0.153)>e^{0.56}$, which improves to $1+4(0.58)^2>e^{0.84}$ when $x\ge0$. These numerical comparisons, and $\cosh(0.82)<1.36$ used later, follow from the sine and cosine series truncated at degrees seven to ten and from
\[
 \sum_{j=0}^8\frac{t^j}{j!}\le e^t\le
 \sum_{j=0}^8\frac{t^j}{j!}+\frac{t^9}{9!(1-t/10)}
 \qquad(0\le t\le1.64)
\]
where for $\cosh$ and $\sinh$ only the even or the odd terms are kept. Finally, for $y=0$ and $|x|<\pi/2$ we have $2\pi\Re \mathfrak a(\beta)=\arctan(2\cos x)<\pi-2|x|$, because $\cos x\le\pi/2-|x|$.
\end{proof}

\begin{lem}\label{branch}
The solution $\eta_\theta=x_\theta-iy_\theta$ of \eqref{etadef} with $\eta_0=0$ continues to all $0\le\theta\le2\pi$. With $n_0=|N|\ge7$ it satisfies
\begin{equation}\label{etaest}
 |x_\theta|\le\theta/n_0,\qquad
 0\le y_\theta\le\frac1{n_0}\int_0^{\theta/n_0}\sec t\dd t<0.152 ,
\end{equation}
and $y_\theta>0$ for $\theta>0$. A critical point of $\Phi^\theta$ is
\begin{equation}\label{point}
 b_\theta=\eta_\theta/\pi,\qquad a_\theta=\mathfrak a(b_\theta).
\end{equation}
Its real part $(\Re a_\theta,\Re b_\theta)$ lies in $\mathcal P$.
\end{lem}
\begin{proof}
For $\zeta=x-iy$ with $|x|<\pi/2$ we have
\[
 \cot(\pi/4+\zeta/2)=\frac{\cos x+i\sinh y}{\cosh y+\sin x}.
\]
Its real part is positive, and continuing the logarithm from $\zeta=0$ we get
\[
 \Re h_0=-\ars(\sin x/\cosh y),\qquad
 \Im h_0=\arctan(\sinh y/\cos x).
\]
Suppose first that $N\ge7$. Taking real parts in \eqref{etadef}, we get
\[
 Ny=\ars(\sin x/\cosh y).
\]
For $0\le x<\pi/2$ this determines a unique $y\ge0$, since as functions of $y$ the left side increases and the right side does not. On the resulting curve $F(\zeta)=N\zeta-i h_0(\zeta)$ is real, and
\[
 \Re F'=N+\frac{\sin x\sinh y}{\cos^2 x+\sinh^2 y}>0,\qquad
 \frac{dF}{dx}=\frac{|F'|^2}{\Re F'}>0.
\]
Here we used $h_0'=-\sec\zeta$ and differentiated $\Im F=0$ along the curve. Hence $F$ increases along the curve, $F=Nx+\Im h_0\ge Nx$, and $F$ reaches $2\pi$ before $x=\pi/2$. This gives the continuation and $x_\theta\le\theta/N$. For $N<0$ we replace the solution for $|N|$ by $-\bar\zeta$, which is legitimate because $h_0(-\bar\zeta)=-\overline{h_0(\zeta)}$. The integral bound in \eqref{etaest} follows from $\ars(\sin x)=\int_0^x\sec t\dd t$.

For $0\le t\le0.9$,
\begin{equation}\label{secant}
 \sec t\le1+t^2/2+t^4/3.
\end{equation}
Indeed, $\cos t\ge1-t^2/2+t^4/25$ there by the alternating series, and $(1-t^2/2+t^4/25)(1+t^2/2+t^4/3)=1+t^4(37-44t^2+4t^4)/300\ge1$. With $d=2\pi/n_0<0.898$ we obtain
\[
 y_\theta\le (d+d^3/6+d^5/15)/7<0.152.
\]
Thus the whole path lies in the rectangle of Lemma~\ref{strip}.

Let $b=\zeta/\pi$, $a=\mathfrak a(b)$ and $w=w(b)$. Substituting $e^{-2\pi i a}=w$, we get
\begin{align}
 (2\sin\pi a)^3&=e^{i\pi(1/2+a)}4\cos\pi(a+b)\cos\pi(a-b),\label{iden}\\
 \frac{\cos\pi(a+b)}{\cos\pi(a-b)}&=e^{h_0(\zeta)-i\zeta}.\notag
\end{align}
Writing $\sqrt w=e^{-\pi i a}$ gives
\[
 2\sin\pi a=\frac{1-w}{i\sqrt w}=\frac{2\cos\zeta}{\sqrt w},
 \qquad
 2\cos\pi(a\pm b)=\frac{e^{\pm i\zeta}+w e^{\mp i\zeta}}{\sqrt w}.
\]
The product of the two cosine expressions is $-8i\cos^3\zeta/w$, and their ratio is $e^{-i\zeta}(1-\sin\zeta)/\cos\zeta$.

To pass to logarithms we check the branches at $\zeta=0$. There the logarithm of the ratio is $0=h_0(0)$. For the first identity, $w=1-2i$ at $\zeta=0$, so
\[
 \arg(2\sin\pi a)=-\tfrac12\arg w,\qquad
 \arg(2\cos\pi a)=-\tfrac\pi4-\tfrac12\arg w .
\]
Since $\Re a=-\arg w/(2\pi)$, we obtain
\[
 -3\arg(2\sin\pi a)+2\arg(2\cos\pi a)+\pi(1/2+\Re a)=0 .
\]
By Lemma~\ref{strip}, all arguments stay in the domains of the logarithms on the whole rectangle and on the real interval $|b|<1/2$. Hence on these sets
\begin{equation}\label{reduced}
 \Phi^\theta_a(\mathfrak a(b),b)=0,\qquad
 \frac{d}{db}\Phi^\theta(\mathfrak a(b),b)=h_0(\pi b)+iN\pi b-i\theta.
\end{equation}
The right side of the second identity vanishes at $b_\theta$ by \eqref{etadef}.
\end{proof}

Write $\eta=x_*-iy_*$, $(a_*,b_*)=(a_{2\pi},b_{2\pi})$, $\Phi_*=\Phi_{0,1}(a_*,b_*)$ and $\sigma_p=\Re\Phi_*$.

\subsection{Filling the Whitehead link}
Let $W$ be the exterior of the Whitehead link with the surgery convention of \cite[\S6.1.2, (6.38)]{CZ}. Filling the crossing circle along the unoriented slope $\mu_2-p\lambda_2$ inserts $p$ full twists in the convention of \cite[Figs.~3--4]{Masbaum}, giving $E_{K_p}$. The disk of the crossing circle meets the other component twice with opposite signs, so the zero framing on that component is unchanged. As in \cite[(6.35)--(6.37)]{CZ}, we use the complex conjugates of the positively oriented shapes of \cite[Fig.~14, (6.1)--(6.2)]{NR}. We denote these shapes, which lie in the lower half-plane, by $w_0,x_0,y_0,z_0$. The edge equations are
\[
 \log w_0+\log x_0+\log y_0+\log z_0=-2\pi i,\qquad
 (1-w_0)(1-x_0)=(1-y_0)(1-z_0)
\]
where the logarithm of the second equation is the branch continued from the regular octahedron. Let $L_\zeta=\log\zeta$ and $D_\zeta=\log(\zeta-1)$, with arguments in $(-\pi,0)$, and let $u_j,v_j$ be the logarithms of the meridian and longitude multipliers of cusp $j$. In terms of the shapes,
\begin{equation}\label{periph}
 \begin{aligned}
 u_1&=D_{w_0}+L_{x_0}+L_{y_0}-D_{y_0}+\pi i,&
 v_1&=2L_{x_0}+2L_{y_0}+2\pi i,\\
 u_2&=D_{w_0}+L_{x_0}+L_{z_0}-D_{z_0}+\pi i,&
 v_2&=2L_{x_0}+2L_{z_0}+2\pi i .
 \end{aligned}
\end{equation}
Let $T_0=i e^{i\eta_\theta}$ and put
\[
 w_0=y_0=-T_0,\qquad x_0=z_0=1/T_0.
\]
Both edge equations hold, and $L_{x_0}+L_{y_0}=-\pi i$ gives $u_1=v_1=0$, so the first cusp stays complete. For the second cusp,
\[
 e^{u_2}=\frac{1+T_0}{T_0(1-T_0)},\qquad
 \frac{1-T_0}{1+T_0}=-i e^{-h_0(\eta_\theta)},\qquad
 L_{x_0}=-i(\pi/2+\eta_\theta).
\]
Both peripheral logarithms vanish at $\theta=0$, so continuation in $\theta$ and \eqref{etadef} give
\begin{equation}\label{filling}
 u_2=h_0(\eta_\theta)-i\eta_\theta,\quad v_2=-4i\eta_\theta,\quad
 -u_2+pv_2=-i\theta.
\end{equation}

\begin{lem}\label{fillem}
At $\theta=2\pi$ the conjugate tetrahedra give the complete hyperbolic structure on $E_{K_p}$.
\end{lem}
\begin{proof}
Put $X=\overline{1/T_0}=i e^{i\overline{\eta_\theta}}$, which lies in $\HH$ because $|x_\theta|<\pi/2$. After conjugation, the positive shapes in the order $(x_0,y_0,z_0,w_0)$ are
\[
 (X,-X^{-1},X,-X^{-1}).
\]
This is the one-cusp deformation of \cite[\S6.2]{NR}, and its peripheral logarithms are the complex conjugates of \eqref{filling}. Hence, for $0<\theta\le2\pi$, the real surgery parameters $(P,Q)$ of \cite[(6.4)--(6.5)]{NR} satisfy
\[
 (P,Q)=\frac{2\pi}{\theta}(-1,p),\qquad
 P\overline{u_2}+Q\overline{v_2}=2\pi i .
\]
They are uniquely determined since $\Re v_2=-4y_\theta\ne0$, and they correspond to the cone angle $\theta$ along the core of the filling. By \cite[Thm.~6.1 and Fig.~16]{NR} the excluded parallelogram has vertices $\pm(-4,1),\pm(0,1)$, and our path avoids it because $|Q|\ge2$. At $\theta=2\pi$ the coefficients $(-1,p)$ form a primitive slope and the cone angle is $2\pi$. We obtain the complete hyperbolic structure on the filling of $W$ along the unoriented slope $(1,-p)$, and the first cusp is complete.
\end{proof}

\begin{prop}\label{volume}
For every $|p|\ge2$ we have $\sigma_p=V(E_{K_p})/(2\pi)>\sigma_0$.
\end{prop}
\begin{proof}
Write $x=x_\theta$, $y=y_\theta$. For nonreal $z$ put
\[
 \mathcal D(z)=\Im\Li_2(z)+\log|z|\arg(1-z),\qquad
 \Li_2(z)=-\int_0^z\frac{\log(1-t)}t\dd t
\]
with principal branches. The Bloch--Wigner function $\mathcal D$ gives the oriented volume of an ideal tetrahedron \cite[\S\S3--4]{Zagier}, and it changes sign under $z\mapsto\bar z$ and under $z\mapsto1/z$. Hence the four positively oriented tetrahedra have total volume
\[
 \mathcal V(\theta)=2\bigl(\mathcal D(T_0)-\mathcal D(-T_0)\bigr).
\]
The differential of $\mathcal D$ is
\[
 d\mathcal D(z)=\log|z|\dd\arg(1-z)-\log|1-z|\dd\arg z.
\]
We have $\log|T_0|=y$, $d\arg T_0=dx$ and
\[
 d\arg\frac{1-T_0}{1+T_0}=-d\Im h_0=-d\theta+N\,dx,\qquad
 \log\left|\frac{1-T_0}{1+T_0}\right|=-\Re h_0=Ny .
\]
Thus
\[
 d\mathcal V=2\{y(-d\theta+N\,dx)-Ny\,dx\}=-2y\,d\theta .
\]
On the other hand, by stationarity the derivatives of $a_\theta$ and $b_\theta$ do not contribute, so
\[
 \frac{d}{d\theta}\bigl(2\pi\Re\Phi^\theta(a_\theta,b_\theta)\bigr)
 =2\pi\Re(-ib_\theta)=2\Im\eta_\theta=-2y .
\]
It remains to compare the values at $\theta=0$. We integrate \eqref{reduced} at $\theta=0$ over $0\le b<1/2$, where $(\Re\mathfrak a(b),b)\in\mathcal T$ by Lemma~\ref{strip}. As $b\to1/2$ we have $\mathfrak a(b)\to0$, so the arguments of $\Lambda$ tend to $0$ or $1$. Since the logarithmic singularities of $\Lambda'$ are integrable, the real part of the phase tends to zero. Hence
\[
 \Re\Phi^0(a_0,0)=-\int_0^{1/2} h_0(\pi b)\dd b
 =2\mathcal G/\pi,
 \qquad \mathcal G=-\int_0^{\pi/4}\log\tan t\dd t .
\]
At $\theta=0$ all four positive shapes equal $i$, and integrating $d\mathcal D$ along $z=it$, $0<t<1$, gives
\[
 \mathcal D(i)=-\int_0^1\frac{\log t}{1+t^2}\dd t=\mathcal G .
\]
Thus $\mathcal V(0)=4\mathcal G=2\pi\Re\Phi^0(a_0,0)$. Since both sides have the same derivative in $\theta$, $\mathcal V(\theta)=2\pi\Re\Phi^\theta(a_\theta,b_\theta)$ for all $\theta$. At $\theta=2\pi$ the left side is $V(E_{K_p})$ by Lemma~\ref{fillem}, and the right side is $2\pi\sigma_p$.

To prove $\sigma_p>\sigma_0$ we bound the decrease of $\Re\Phi^\theta(a_\theta,b_\theta)$ along the path. Recall that $2\mathcal G/\pi=4\Lambda(1/4)$, as one sees by writing $\log\tan t=\log(2\sin t)-\log(2\cos t)$ and substituting $t\mapsto\pi/2-t$ in the second term. Integrating \eqref{etaest} over $\theta$ and interchanging the two integrations, we get, for $d=2\pi/|N|$,
\begin{align*}
 4\Lambda(1/4)-\sigma_p
 &=\frac1\pi\int_0^{2\pi} y_\theta\dd\theta
 \le\frac1\pi\int_0^d (d-t)\sec t\dd t\\
 &\le\frac{d^2+d^4/12+d^6/45}{2\pi}<0.139 .
\end{align*}
Here we used \eqref{secant} and $d<0.898$. Lemma~\ref{elementary} now gives $\sigma_p>0.58304-0.139>0.444$.
\end{proof}

\subsection{The unfilled cusp}
\begin{prop}\label{shape}
With respect to $(\mu,\lambda)$, the cusp shape of $K_p$ is
\[
 \tau_{K_p}=2i\cot(\pi a_*)=2+2i/\cos\eta\in\HH .
\]
\end{prop}
\begin{proof}
At $\theta=2\pi$ write $\alpha_0=-T_0$, $\beta_0=1/T_0=-1/\alpha_0$, $k_0=\alpha_0/(\alpha_0-1)$ and $l_0=\beta_0/(\beta_0-1)=1/(\alpha_0+1)$. Let $W',X',Y',Z'$ be the derivatives of $\log w_0,\log x_0,\log y_0,\log z_0$ along a deformation of the shapes. The edge equations give
\[
 W'+X'+Y'+Z'=0,\qquad k_0(W'-Y')+l_0(X'-Z')=0 .
\]
Set $\delta_1=X'+Y'$ and $\delta_2=W'-Y'$. Then
\[
 X'-Z'=2\delta_1+\delta_2,\qquad (k_0+l_0)\delta_2=-2l_0\delta_1.
\]
Here $k_0+l_0=(\alpha_0^2+2\alpha_0-1)/(\alpha_0^2-1)$ is nonzero, since $\alpha_0$ is not real while the roots of $\alpha_0^2+2\alpha_0-1$ are. We may choose $\delta_1\ne0$ and $Y'$ freely and then recover $X',W',Z'$ from these equations, so the linearized edge equations have rank two. By the implicit function theorem this tangent vector is realized by a deformation, and \eqref{periph} gives
\[
 du_1=\left(1-\frac{2k_0l_0}{k_0+l_0}\right)\delta_1,\qquad
 dv_1=2\delta_1.
\]

Use the developed ideal vertex of a fixed lift of the first cusp as the common fixed point. The vertex varies locally analytically with the shapes, so we may keep it at $\infty$ by a locally analytic change of coordinates. The meridian and longitude then act by commuting similarities, so
\[
 z\mapsto e^{u_1}z+M,\qquad z\mapsto e^{v_1}z+L,\qquad
 (e^{v_1}-1)M=(e^{u_1}-1)L .
\]
At our point the first cusp is complete, so $u_1=v_1=0$ and $M,L\ne0$. Differentiating, we get $M\,dv_1=L\,du_1$. Hence $du_1\ne0$, and $dv_1/du_1=L/M$ for every such deformation with $\delta_1\ne0$.

Since the two components of the Whitehead link have linking number zero, the preferred longitude of the first component is still the preferred longitude of $K_p$ after the filling. Consequently
\[
 \frac{dv_1}{du_1}=\frac{2(k_0+l_0)}{k_0+l_0-2k_0l_0}
 =2+\frac4{\alpha_0-1/\alpha_0}
 =2+\frac{2i}{\cos\eta}=2i\cot(\pi a_*).
\]
Its imaginary part is positive because $\Re\cos\eta>0$. This agrees with \cite[(6.6)]{NR}, where the basis $(\mu,-\lambda)$ is used for the positive shapes. With $X=\overline{1/T_0}$ as in Lemma~\ref{fillem}, their cusp parameter is $4X/(1-X^2)-2$, whose negative conjugate is $2+2i/\cos\eta$.
\end{proof}

\section{Contour deformation and the leading coefficient}\label{sec:contour}

\subsection{Deformation of the slices}
We move the second coordinate into the complex domain so that it passes through $b_*$ near the maximum and stays real near the ends of its range. For each value of the second coordinate, the imaginary part of the first coordinate is then taken from \eqref{asol}.

Choose a smooth even function $\rho:\R\to[0,1]$ equal to one on $|x|\le0.94$ and zero on $|x|\ge0.95$. For real $(a,b)\in\mathcal P$ set
\begin{equation}\label{graph}
 \begin{gathered}
 x=\pi b,\quad h_*(x)=y_*\rho(x),\quad
 A_*(x)=A(x,h_*(x)),\quad B_*(x)=2h_*(x),\\
 \Gamma_\lambda(a,b)=
 \left(a+\frac{i\lambda A_*(x)}{2\pi},\
       b-\frac{i\lambda B_*(x)}{2\pi}\right),\qquad 0\le\lambda\le1.
 \end{gathered}
\end{equation}
Write $\Gamma=\Gamma_1$ and $\beta=b-ih_*(x)/\pi$. By construction the first coordinate of $\Gamma$ has imaginary part $\Im \mathfrak a(\beta)$. The deformation does not change real parts, so all the analytic factors stay in the strips of Section~\ref{sec:real}.

\begin{lem}\label{curvature}
For fixed $b$ the real part of $\Phi_{0,1}\circ\Gamma$ is strictly concave in $a$. For fixed $(a,b)\in\mathcal P$ the real part of $\Phi_{0,1}\circ\Gamma_\lambda$ is convex in $\lambda$.
\end{lem}
\begin{proof}
Fix a real base point, let $\epsilon_b=1$ for $b\ge0$ and $\epsilon_b=-1$ for $b<0$, and write
\[
 u=2\pi a,\quad v=2\pi|b|,\quad
 \ell=\lambda A_*(x),\quad \omega=\epsilon_b\lambda B_*(x).
\]
When $b<0$ we also change the sign of the second tangent coordinate. For a real tangent vector $(s,t)$ in these coordinates, the quadratic form $-\Re\Phi_{0,1}''/\pi$ at $\Gamma_\lambda(a,b)$ takes the value
\begin{equation}\label{hess}
 \begin{aligned}
 \mathcal Q(s,t)&=q_a s^2+q_-(s-t)^2+q_+(s+t)^2,\\
 q_a&=\frac{3\sin u}{\cosh\ell-\cos u},\qquad
 q_\pm=\frac{\sin(u\pm v)}{\cosh(\ell\mp\omega)+\cos(u\pm v)} .
 \end{aligned}
\end{equation}
This follows from $\Lambda''(z)=-\pi\cot(\pi z)$ and
\[
 \Re\cot(\pi z)=\frac{\sin(2\pi\Re z)}{\cosh(2\pi\Im z)-\cos(2\pi\Re z)} .
\]
The quadratic polynomial in \eqref{phase} does not contribute, since its Hessian is purely imaginary. As $u+v<\pi$, both $q_a$ and $q_+$ are positive. It suffices to check positivity of $\mathcal Q$ on $(1,0)$ and on the displacement $\partial_\lambda\Gamma_\lambda/i$.

Suppose first that $B_*(x)=0$. We show that $\mathcal Q(1,0)>0$ on all of $\mathcal T$, for every imaginary shift of $a$. With $\omega=0$, $C=\cosh \ell$, $c_0=\cos u$ and $d_0=\cos v$,
\begin{equation}\label{horizontal}
 \frac{q_a+q_-+q_+}{\sin u}
 =\frac{3}{C-c_0}+
 \frac{2(c_0+Cd_0)}{(C+\cos(u+v))(C+\cos(u-v))}.
\end{equation}
If the second term is negative, then $u+v<\pi$ forces $c_0>0$, $-c_0<d_0<0$ and $C>1$, so $c_0+Cd_0\ge-c_0(C-1)$. Moreover $v>\pi/2>u$, hence $\cos(u-v)\ge\cos v>-c_0$, and therefore
\[
 (C+\cos(u+v))(C+\cos(u-v))>(C-1)(C-c_0).
\]
Thus the right side of \eqref{horizontal} is at least $(3-2c_0)/(C-c_0)>0$. When $B_*(x)=0$ the displacement is a multiple of $(1,0)$, so this settles that case.

Suppose next that $B_*(x)>0$. Then $|x|\le0.95$, so $v\le1.90$. Write $A=A_*(x)$ and $B=B_*(x)$. Divided by its positive first component, the displacement has direction
\[
 (1,-\epsilon_b B/A).
\]
If $u\ge v$, which includes the case $b=0$, every term in \eqref{hess} is nonnegative and $q_a>0$ suffices. Suppose $u<v$. Since $u+v<\pi$, we have $0<u<\pi/2$, and the only negative term is the one with coefficient $q_-$. On each of the two vectors its multiplier $(s-t)^2$ is at most
\begin{equation}\label{multiplierbound}
 \begin{cases}
 1 & (b<0),\\
 (1+0.304/0.42)^2<3 & (b>0).
 \end{cases}
\end{equation}
Indeed, $B\le0.304$, and by \eqref{Aheight} we have $A>0.28$ for $b<0$ and $A>0.42$ for $b>0$.

The cutoff $a>0.06$ gives $u>0.12\pi$, hence $v-u<1.90-0.12\pi<\pi/2$. Put $C=\cosh \ell\le\cosh(0.82)<1.36$. Since $\sin(0.12\pi)>0.36$ by $\sin t\ge t-t^3/6$, we have
\[
 C<\frac{1+\sin u}{\cos u}=\frac{\cos u}{1-\sin u},
 \qquad\text{hence}\qquad q_a=\frac{3\sin u}{C-\cos u}>\frac3C.
\]
For $b>0$ we have $\omega\ge0$, and $|q_-|\le1/C$ because $\cos(u-v)>0$. For $b<0$ we have $|q_-|\le1$ and $3/C>1$. In either case \eqref{multiplierbound} makes the negative contribution strictly smaller than $q_a$.

Since the shifts in \eqref{graph} do not depend on $a$, positivity on $(1,0)$ gives strict concavity in $a$ for fixed $b$. For a fixed base point the homotopy is a straight imaginary displacement, and the second derivative of the real part of the phase along it is minus the second derivative of $\Re\Phi_{0,1}$ in the corresponding real direction. This gives convexity in $\lambda$.
\end{proof}

\begin{prop}\label{dominance}
On $\mathcal P$, the function $\Re(\Phi_{0,1}\circ\Gamma)$ has a unique maximum, attained at $(\Re a_*,\Re b_*)$ with value $\sigma_p$, and its Hessian there is negative definite.
\end{prop}
\begin{proof}
Put
\[
 \mathcal F(\beta)=\Phi_{0,1}(\mathfrak a(\beta),\beta),\qquad
 G(x,y)=\Re\mathcal F((x-iy)/\pi).
\]
These functions are defined near the rectangle of Lemma~\ref{strip} and near the segment $y=0$, $|x|<\pi/2$. By \eqref{reduced},
\begin{equation}\label{reducedcurvature}
 \mathcal F''(\beta)=\pi(iN-\sec(\pi\beta)),\qquad
 G_{xx}=-G_{yy}=-\frac{\cos x\cosh y}{\pi(\cos^2 x+\sinh^2 y)}<0.
\end{equation}
The term $iN$, which contains $p$, is purely imaginary and does not contribute to $G_{xx}$. For $|x|\le0.95$, Lemma~\ref{strip} shows that $(\Re\mathfrak a(\beta),b)$ lies in $\mathcal P$, and Lemma~\ref{curvature} gives
\begin{equation}\label{slicebound}
 \Re\Phi_{0,1}(\Gamma(a,b))\le G(x,h_*(x)),
\end{equation}
with equality exactly at $a=\Re \mathfrak a(\beta)$. For $|x|>0.95$ we have $h_*(x)=0$. The real part $(\Re\mathfrak a(b),b)$ of the critical point of the slice then lies in $\mathcal T$ by Lemma~\ref{strip}, and since \eqref{horizontal} gives concavity on all of $\mathcal T$, \eqref{slicebound} also holds when this point lies outside $\mathcal P$.

By \eqref{reducedcurvature} and stationarity, the maximum of $G(x,y_*)$ over $|x|\le0.95$ is attained only at $x=x_*$, with value $\sigma_p$. We have $|x_*|\le2\pi/7<0.898$. On the real axis, $G(0,0)=4\Lambda(1/4)$ by the proof of Proposition~\ref{volume}, $G_x(0,0)=0$ and $G_{xx}(x,0)=-\sec x/\pi\le-1/\pi$. Hence, for $0.94\le|x|<\pi/2$,
\begin{equation}\label{tailbound}
 G(x,0)\le4\Lambda(1/4)-\frac{x^2}{2\pi}
 \le 0.58320-\frac{0.94^2}{2\pi}<0.444<\sigma_p.
\end{equation}
For $0.94\le|x|\le0.95$, both $G(x,0)$ and $G(x,y_*)$ are strictly below $\sigma_p$, the first by \eqref{tailbound} and the second because $|x_*|<0.94$. Since $G$ is convex in $y$ by \eqref{reducedcurvature}, the same holds for $G(x,h_*(x))$. Together with \eqref{slicebound}, this proves that the maximum on the whole contour is unique.

Near $x_*$ the height $h_*$ is constant, and we use the local real coordinates
\[
 s=a-\Re \mathfrak a((x-iy_*)/\pi),\qquad x=\pi b .
\]
The derivative in $s$ vanishes identically on $s=0$, so the mixed second derivative vanishes there. The diagonal entries of the real Hessian are the slice curvature, which is negative, and $G_{xx}(x_*,y_*)<0$.
\end{proof}

\subsection{The remaining Fourier modes}
Choose the collar of Lemma~\ref{cut} so thin that $(\Re a_*,\Re b_*)$ lies in the interior of $\{\chi=1\}$. On $\operatorname{supp}d\chi$ the real part of $\Phi_{0,1}$ is strictly below $\sigma_p$ both before the deformation (by Lemma~\ref{cut}) and after it (by Proposition~\ref{dominance}). By compactness and the convexity in Lemma~\ref{curvature}, there is a uniform gap on this support along the whole deformation. For $j=0$ and $\nu>1$, the real part of $\Phi_{0,\nu}$ on $\Gamma_\lambda$ is that of $\Phi_{0,1}$ plus
\[
 -(\nu-1)\lambda B_*(x).
\]
At $\lambda=1$ this gives $\Re(\Phi_{0,2}\circ\Gamma)<\sigma_p$ on the support of $\chi$, because $\Re(\Phi_{0,1}\circ\Gamma)$ reaches $\sigma_p$ only at $(\Re a_*,\Re b_*)$, where $B_*=2y_*>0$. By compactness the gap is uniform, and since the extra term decreases in $\nu$, it holds for every $\nu\ge2$.

For $j\ne0$ we translate only the first coordinate, $a\mapsto a+iY'$, and keep $b$ real. Convexity in $Y'$ follows from \eqref{horizontal}. To evaluate the real part at the end of the translation, we use, for $0<z<1$ and real $Y'$,
\[
 2\pi\Re\Lambda(z+iY')=
 \sum_{n\ge1}\frac{e^{-2\pi n|Y'|}\sin(2\pi nz)}{n^2}
 +2\pi^2(1/2-z)|Y'|.
\]
For $Y'=0$ this is the Fourier series $2\pi\Lambda(z)=\sum_{n\ge1}\sin(2\pi nz)/n^2$, obtained by integrating the series of $\log|2\sin\pi z|$. For $Y'>0$ we write
\[
 2\sin\pi(z+iY')=i e^{-i\pi(z+iY')}(1-e^{2\pi i z-2\pi Y'}).
\]
Expanding the logarithm of the last factor shows that both sides have the same derivative $2\pi\arg(2\sin\pi(z+iY'))$ in $Y'$, and the case $Y'<0$ follows by conjugation. Substituting this into $\Phi_{j,\nu}$, we get, uniformly on the support of $\chi$,
\begin{equation}\label{vertical}
 \Re\Phi_{j,\nu}(a+iY',b)=
 \pi(3/2-a)|Y'|-\pi(1/2+a-2j)Y'+O(e^{-2\pi|Y'|}).
\end{equation}
Take $Y'=-L$ for $j\ge1$ and $Y'=L$ for $j\le-1$, with $L$ large and fixed. The linear terms are then $2\pi(1-j)L$ and $\pi(1-2a+2j)L$, respectively, and both are nonpositive. Even for $j=1$, where the linear term vanishes, the real part at the endpoint is $O(e^{-2\pi L})$ and hence uniformly below $\sigma_p$. By convexity the collar bound holds along the whole translation, independently of $\nu$.

For a smooth deformation $\gamma$ that preserves real parts, we write
\[
 I_{j,\nu}(\gamma)=\int_{\mathcal P}\chi\,
 \gamma^*\!\left(H_R P_c(1-a)e^{R\Phi_{j,\nu}}\,da\wedge db\right).
\]
Thus $I_{j,\nu}(\mathrm{id})=I_{j,\nu}$.

\begin{lem}\label{sumerror}
For some $\epsilon>0$ and uniformly in $0\le c\le R/2$,
\[
 |I_{0,1}-I_{0,1}(\Gamma)|
 +\sum_{(j,\nu)\ne(0,1),\,\nu\ge1}|I_{j,\nu}|
 =O(e^{R(\sigma_p-\epsilon)}).
\]
\end{lem}
\begin{proof}
Let $(j,\nu)\ne(0,1)$. With $\Delta=\partial_a^2+\partial_b^2$, integration by parts in the real coordinates gives
\begin{align*}
 &(1+4\pi^2(j^2+\nu^2))^2 I_{j,\nu}\\
 &\qquad=\int_{\mathcal P} e^{-2\pi i R(ja+\nu b)}
 (1-R^{-2}\Delta)^2\bigl(\chi H_R P_c(1-a)e^{R\Phi}\bigr)\dd a\dd b .
\end{align*}
Terms in which $\chi$ is differentiated are supported in the collar, where they are already exponentially smaller than $e^{R\sigma_p}$. Every other term is $\chi$ times a holomorphic amplitude times $e^{R\Phi}$, and the amplitude is bounded on the compact sets swept out by the deformations. Lemmas~\ref{mult} and~\ref{interp} control all the derivatives that occur, and each derivative of the exponential costs at most one factor $R$.

Let $\Omega$ be any of the resulting holomorphic two-forms, including the Fourier factor. We use the homotopy $\gamma_\lambda=\Gamma_\lambda$ for $j=0$ and the translation $a\mapsto a+i\lambda Y'$ for $j\ne0$, and we extend $\chi$ to complex arguments by $\chi(\Re a,\Re b)$. Stokes' theorem gives
\[
 \int_{\mathcal P}\chi\,\gamma_1^*\Omega-\int_{\mathcal P}\chi\,\Omega
 =\int_{[0,1]\times\mathcal P}\gamma^*(d\chi\wedge\Omega),
 \qquad \gamma(\lambda,a,b)=\gamma_\lambda(a,b).
\]
Since the homotopies do not change real parts, the right side only involves points over the collar, where the bounds of this section apply. The maps have uniformly bounded first derivatives on the fixed compact support. In particular,
\begin{equation}\label{jacobian}
 \Gamma_\lambda^*(da\wedge db)
  =(1-i\lambda h_*'(x))\,da\wedge db.
\end{equation}
The collar and endpoint bounds therefore give
\[
 |I_{j,\nu}|\le\frac{C e^{R(\sigma_p-\epsilon)}}{(1+4\pi^2(j^2+\nu^2))^2}
 \quad\bigl(\nu\ge1,\ (j,\nu)\ne(0,1)\bigr).
\]
This is summable over the lattice. For $(j,\nu)=(0,1)$ we apply the Stokes identity directly to the original form, without integrating by parts. The difference $I_{0,1}-I_{0,1}(\Gamma)$ then involves only the collar.
\end{proof}

\subsection{Evaluation at the critical point}
By Lemma~\ref{interp} and \eqref{phase}, $H_R=H_\infty+O(R^{-1})$ on compact sets, where
\[
 H_\infty(a,b)=\frac{e^{i\pi(1-a)}\sin(2\pi(1/2+b))}
 {(2\sin\pi u_+)^{1/2}(2\sin\pi u_-)^{1/2}} .
\]
The square roots are positive on the real polygon. Let $\xi_*=(\Re a_*,\Re b_*)$ and $\Psi=\Phi_{0,1}\circ\Gamma$. Near $\xi_*$ the function $h_*$ is constant, so the Jacobian factor in \eqref{jacobian} equals one. Since $\Phi_{0,1}$ is stationary at $(a_*,b_*)$, the term with the second derivative of $\Gamma$ drops out of the chain rule, and
\[
 V_0=D\Gamma(\xi_*)=\begin{pmatrix}1&iA_*'(x_*)/2\\0&1\end{pmatrix},
 \qquad
 \Psi''(\xi_*)=V_0^{\mathsf T}\Phi_{0,1}''(a_*,b_*)V_0 .
\]
Since $\det V_0=1$, the two Hessians have the same determinant. Define
\begin{equation}\label{cp}
 C_p=\frac{2\pi H_\infty(a_*,b_*)}{\sqrt{\det(-\Psi''(\xi_*))}}.
\end{equation}
The branch of the square root is fixed by $\int_{\R^2}e^{-v^{\mathsf T}\mathcal Hv/2}\dd v=2\pi/\sqrt{\det\mathcal H}$ for $\mathcal H=-\Psi''(\xi_*)$. The integral converges because $\Re\mathcal H$ is positive definite by Proposition~\ref{dominance}. To evaluate it, write $\mathcal H=L+iM$ with $L,M$ real symmetric. The substitution $v=L^{-1/2}v'$ and an orthogonal diagonalization of $L^{-1/2}ML^{-1/2}$ reduce it to two one-dimensional Gaussian integrals.

\begin{prop}\label{leading}
Uniformly in $0\le c\le R/2$,
\begin{equation}\label{mainintegral}
 I_{0,1}=\frac{e^{R\Phi_*}}{R}
 \left(C_p P_c(1-a_*)+O(R^{-1} e^{-\kappa c^2/R})\right).
\end{equation}
Moreover $C_p\ne0$ and
\begin{equation}\label{cp2}
 C_p^2=\frac{2U^2(1-U^2)}{1-iNU}.
\end{equation}
\end{prop}
\begin{proof}
In the real coordinates, $\xi_*$ lies in the interior of $\{\chi=1\}$. Near $\xi_*$ the real part of $\Psi$ decreases quadratically, and away from $\xi_*$ it has a uniform gap on the support of $\chi$. We rescale the displacement from $\xi_*$ by $R^{-1/2}$, with new variable $v\in\R^2$. For $|v|\le R^{1/12}$ we expand $\Psi$ to third order and the amplitude to first order. In particular,
\[
 R\bigl(\Psi(\xi_*+R^{-1/2}v)-\Phi_*\bigr)
 =-\tfrac12 v^{\mathsf T}\mathcal H v+
 \frac{D^3\Psi(\xi_*)[v,v,v]}{6\sqrt R}+O(R^{-1}|v|^4).
\]
After the Gaussian factor is extracted, the terms of order $R^{-1/2}$ are odd in $v$ and integrate to zero. The remainder is bounded by a constant times
\[
 R^{-1}e^{-\kappa c^2/R}\int_{\R^2}(1+|v|^6)e^{-\epsilon|v|^2}\dd v .
\]
Indeed, for $|v|\le R^{1/12}$ the cubic term in the exponent is $O(R^{-1/2}|v|^3)$, the quartic remainder is $O(R^{-1}|v|^4)$, and \eqref{der} bounds the derivatives of the amplitude with the same decay in $c$. Outside this ball we use the quadratic decrease near $\xi_*$ and the gap away from it. The contour error of Lemma~\ref{sumerror} has the required form once $\kappa$ is decreased, since $c^2/R\le R/4$. This proves \eqref{mainintegral}. Finally, $C_p\ne0$, because the factor $\sin(2\pi(1/2+b_*))$ of $H_\infty(a_*,b_*)$ does not vanish when $\Im b_*<0$.

To compute the determinant, put $w=1-2iU$. From \eqref{iden} we have
\[
 4\cos\pi(a_*+b_*)\cos\pi(a_*-b_*)=-8iU^3/w,\qquad
 \cot\pi a_*=1/U-i .
\]
Using $\tan\pi(a_*+b_*)+\tan\pi(a_*-b_*)=(1-w^2)/(4U^3)$ in $\Phi_{aa}$, and squaring $H_\infty$, we find
\[
 \Phi_{aa}=-\pi i w^2/U^2,\qquad
 H_\infty^2=\frac{iw^2(1-U^2)}{2U}.
\]
Differentiating \eqref{reduced} shows that the Schur complement $\Phi_{bb}-\Phi_{ab}^2/\Phi_{aa}$ equals $\pi(iN-1/U)$. Thus
\[
 \det(-\Psi''(\xi_*))=\Phi_{aa}\,\pi(iN-1/U)
 =\frac{\pi^2 i w^2(1-iNU)}{U^3}.
\]
Inserting this and $H_\infty^2$ into \eqref{cp} gives \eqref{cp2}.
\end{proof}

\section{Gaussian states and the exterior invariant}\label{sec:fig}
\subsection{From the integral to the state}
Let $|p|\ge2$. We combine \eqref{sum} and \eqref{poisson} with Lemma~\ref{sumerror} and Proposition~\ref{leading}. Poisson summation contributes the factor $R^2$, the prefactor in \eqref{sum} the factor $R^{-1/2}$, the integral \eqref{mainintegral} the factor $R^{-1}$, and the frequencies $\nu=\pm1$ the factor $2i(-1)^m$. Since $2\sqrt R/\sqrt r=\sqrt2$, we obtain for $0\le c\le R/2$
\[
 W_{m-c}=2\sqrt2\,i(-1)^{m+c}\omega_{r,p}\,e^{R\Phi_*}
 \left(C_pP_c(1-a_*)+O(R^{-1}e^{-\kappa c^2/R})\right).
\]
Here and below, the constant $\kappa>0$ may decrease from line to line. Taking $c=0$ and dividing, we get
\begin{equation}\label{topratio}
 \begin{aligned}
 |W_m|&=2\sqrt2 |C_p|e^{R\sigma_p}(1+O(R^{-1})),\\
 f_{r,K_p}(c)&=P_c(1-a_*)+O(R^{-1}e^{-\kappa c^2/R}).
 \end{aligned}
\end{equation}
For $c>R/2$, Lemma~\ref{cut} and $\sigma_p>\sigma_0$ show that $f_{r,K_p}(c)$ is exponentially small. Since $\sin(\pi m/R)=\sin(\pi/(2R))$, the highest color of the reduced polynomial satisfies $|J_m|\sim(4|C_p|/\pi)R^{3/2}e^{R\sigma_p}$.

Set $D=\cot(\pi a_*)$. Then $2iD=\tau_{K_p}$ by Proposition~\ref{shape}, so $\Re D>0$ and $e^{-\pi Dc(c+1)/R}=e^{\pi i\tau_{K_p}c(c+1)/r}$. For $c\le R^{3/5}$, \eqref{expand} gives
\[
 \left|P_c(1-a_*)-e^{-\pi D c(c+1)/R}\right|
 \le C R^{-1}(c/\sqrt R)^4 e^{-\kappa c^2/R}.
\]
The factor $(c/\sqrt R)^4$ is absorbed by decreasing $\kappa$. For $R^{3/5}<c\le R/2$, \eqref{der} and $\Re D>0$ bound the difference by $C e^{-\kappa c^2/R}$, and since $c^2/R>R^{1/5}$, decreasing $\kappa$ once more gives the factor $R^{-1}$. For $R/2<c<m$ both $f_{r,K_p}(c)$ and the Gaussian term are exponentially small.

This proves \eqref{prof}. By Proposition~\ref{volume}, $R\sigma_p=rV(E_{K_p})/(4\pi)$, and by \eqref{cp2},
\[
 B_{K_p}^2=8|C_p|^2=16\left|\frac{U^2(1-U^2)}{1-iNU}\right|.
\]
Hence \eqref{top} and \eqref{constants} follow.

\subsection{Cancellation for the figure-eight knot}
For $4_1$ we start from \cite[Thm.~5.1 and the example following it]{Masbaum} or \cite[(30)--(31)]{KMW}. Dividing the latter formula by $[n]$ and writing the real sine factors as $\{j\}/i$, we get
\[
 J_n(4_1;q)=\sum_{k=0}^{n-1}\prod_{d=1}^k\{n+d\}\{n-d\}.
\]
As in Lemma~\ref{cut}, the logarithm of the modulus of a weighted term is at most $R[-\Lambda(t+\alpha)-\Lambda(t-\alpha)]+O(\log R)$. Since $\Lambda$ attains its minimum at $5/6$ modulo one, the exponent divided by $R$ is at most $\sigma=2\Lambda(1/6)$, and on $0\le t\le\alpha\le1$ equality holds only at
\[
 (t,\alpha)=(5/6,1),\qquad (1/3,1/2).
\]
Indeed, equality requires $\alpha-t=1/6$ and $\alpha+t\in\{5/6,11/6\}$. The figure-eight exterior decomposes into two regular ideal tetrahedra, of total volume $2v_3=4\pi\Lambda(1/6)$, since $\mathcal D(e^{i\pi/3})=-\int_0^{\pi/3}\log(2\sin(t/2))\dd t=2\pi\Lambda(1/6)$ \cite[\S4]{Zagier}. Thus $\sigma=V(E_{4_1})/(2\pi)$. The cusp shape $\tau_{4_1}=2i\sqrt3$ is the complex conjugate of the ratio given after \cite[(6.2)]{Ballas}.

We take smooth product cutoffs in $(t,\alpha)$, supported in disjoint small rectangles around these two points and equal to one on smaller rectangles. Outside the smaller rectangles the exponent is at most $\sigma-\delta$ for some $\delta>0$.

Consider first the rectangle around $(1/3,1/2)$. There $k<n$ and $n+k<R$ for large $R$, and the weighted product is exactly
\[
 \frac{(-1)^k}{2}\frac{S_R(n+k)}{S_R(n-k-1)}
 =\frac{(-1)^k}{2}\exp\{\mathcal L_R(\alpha+t)-\mathcal L_R(\alpha-t)\}.
\]
Let $F(t)$ be this expression without the sign $(-1)^k$, multiplied by the cutoff. With $\widehat F(v)=\int_{\R} F(t)e^{-2\pi ivt}\dd t$, Poisson summation gives
\[
 \sum_{k\in\Z}(-1)^k F((k+1/2)/R)
 =R\sum_{\nu\in\Z+1/2} e^{i\pi\nu}\widehat F(R\nu).
\]
Here we used $e^{i\pi Rt}=i(-1)^k$ at the node $t=(k+1/2)/R$.

By Lemma~\ref{interp}, $F(t)$ is the cutoff times $\tfrac12 e^{R\varphi(t)}(1+O(R^{-1}))$, with a holomorphic error, where $\varphi(t)=-\Lambda(\alpha+t)+\Lambda(\alpha-t)$. Since $\varphi$ is real on the real axis, its first-order change under an imaginary displacement is purely imaginary, and for small displacements the arguments of $\Lambda$ stay in a fixed compact subset of the strip. Hence, for small $\epsilon>0$ and uniformly in $\alpha$,
\[
 \Re\bigl(\varphi(t')-2\pi i\nu t'\bigr)
 \le \sigma+C\epsilon^2-2\pi|\nu|\epsilon
 \le \sigma-\pi\epsilon/2,\qquad
 t'=t-i\epsilon\operatorname{sgn}(\nu).
\]
On the support of the derivative of the cutoff the real phase already has a fixed gap, which persists under the displacement for small $\epsilon$. Applying $1-R^{-2}\partial_t^2$ once before the shift, as in Lemma~\ref{sumerror}, we bound each integral by
\[
 C(1+4\pi^2\nu^2)^{-1}e^{R(\sigma-\epsilon')}
\]
for some $\epsilon'>0$. Even with the factor $R$, the contribution of this rectangle is exponentially smaller than $e^{R\sigma}$.

In the rectangle around $(5/6,1)$ we have $c\le R/2$. With $a=1-t$, the weighted term at the top color is
\[
 \frac r{2S_R(m-k)S_R(m-k-1)}
 =e^{-\mathcal L_R(a+h/2)-\mathcal L_R(a-h/2)}
 =e^{2R\Lambda(a)}(1+O(R^{-1})).
\]
The relative error is holomorphic on a fixed complex neighborhood. For the other colors we multiply by $(-1)^c P_c(1-a)$ as in Lemma~\ref{mult}. Now $Ra\in\Z$, and the same contour shift bounds all nonzero frequencies, which are now integers, with \eqref{der} controlling the multiplier.

Suppose that $\alpha$ is so close to $1$ that the cutoff in $\alpha$ equals one. The phase $2\Lambda(a)$ has a strict maximum at $a=1/6$, with second derivative $-2\pi\sqrt3$, so the zero frequency, together with the factor $R$ from the lattice, gives $R\sqrt{2\pi/(2\pi\sqrt3 R)}=3^{-1/4}\sqrt R$. The Taylor argument in the proof of Proposition~\ref{leading} now gives
\begin{align*}
 \sin(\pi m/R)J_m&=3^{-1/4}\sqrt R\,e^{R\sigma}(1+O(R^{-1})),\\
 f_{r,4_1}(c)&=P_c(5/6)+O(R^{-1}e^{-\kappa c^2/R}).
\end{align*}
For the remaining colors, with $\alpha$ outside this interval, the whole sum is exponentially smaller than $e^{R\sigma}$ by the cancellation above and compactness, and for these colors $c$ is at least a positive constant times $R$. Since $\cot(\pi/6)=\sqrt3$, the argument following \eqref{topratio} proves \eqref{prof} with $\tau=2i\sqrt3$, and multiplying by $2/\sqrt r$ gives $B_{4_1}^2=2/\sqrt3$ in \eqref{top}.

\subsection{Midpoint estimates and the exterior volume formula}
For every integer $s$ set $x_s=(s+1/2)/\sqrt r$, and for a vector $v=(v_c)_{0\le c<m}$ put $\|v\|_r^2=r^{-1/2}\sum_{c=0}^{m-1}|v_c|^2$. Then \eqref{prof} gives
\begin{equation}\label{midpoint}
 |f_{r,K}(c)-G_{\tau_K}(x_c)|\le C r^{-1}e^{-\kappa c^2/r},\qquad
 \|f_{r,K}- (G_{\tau_K}(x_c))_c\|_r=O(r^{-1}).
\end{equation}
Indeed, $(c+1/2)^2=c(c+1)+1/4$ and $\sum_{c\ge0}e^{-2\kappa c^2/r}=O(\sqrt r)$. On $I_c$, whose midpoint is $x_c$, the Cauchy--Schwarz inequality gives
\[
 \int_{I_c}|G_{\tau_K}(x)-G_{\tau_K}(x_c)|^2\dd x
 \le r^{-1}\int_{I_c}|G_{\tau_K}'(x)|^2\dd x .
\]
Summing over $c$, and using the exponential decay of $G_{\tau_K}$ beyond the last interval, we obtain the $L^2$ estimate of Theorem~\ref{A}.

Passing to the mirror image replaces $J_n(K;q)$ by its complex conjugate and $\tau_K$ by $-\overline{\tau_K}$. Since $G_{-\bar\tau}=\overline{G_\tau}$, Theorem~\ref{A} also holds for the mirrors.

For a smooth function $g$ on an interval $I$ of length $\ell$ with midpoint $x_I$, Taylor's formula with integral remainder gives
\[
 \left|\int_I g(x)\dd x-\ell g(x_I)\right|
 \le \ell^2\int_I |g''(x)|\dd x .
\]
We apply this with $\ell=r^{-1/2}$ to $|G_{\tau_K}|^2$. Summing over the intervals and using \eqref{midpoint}, we get
\[
 \frac{Q_r(K)}{\sqrt r\,|W_m(K)|^2}=\|f_{r,K}\|_r^2
 =\int_0^\infty e^{-2\pi y_K x^2}\dd x+O(r^{-1})
 =\frac1{2\sqrt{2y_K}}+O(r^{-1}).
\]
Together with \eqref{top} this gives \eqref{TVK}. For $4_1$ the leading coefficient is $1/(2\,3^{3/4})$, in agreement with \cite[Thm.~8]{WA}. For the unknot, $Q_r=\frac4r\sum_{n=1}^m\sin^2(2\pi n/r)=1$, and for a trefoil the limit in \eqref{volumeLimit} is zero by \cite[Thm.~1.8]{DKY}.

\subsection{Connected sums}
Let $K=L_1\#\cdots\#L_d$, where each $L_j$ is a twist knot. Reduced colored Jones polynomials are multiplicative, so $J_n(K;q)=\prod_j J_n(L_j;q)$. We follow the argument of \cite[following Cor.~5.4]{DKY}. Since $\sin(\pi n/R)\ge\sin(\pi/r)$ for $1\le n\le m$,
\[
 |J_n(L_j;q)|^2\le\frac{r\,Q_r(L_j)}{4\sin^2(\pi n/R)}
 \le C r^3 Q_r(L_j).
\]
Consequently $Q_r(K)\le C_d r^{3d}\prod_jQ_r(L_j)$, while the highest color gives
\[
 Q_r(K)\ge\frac4r\sin^2(\pi/r)\prod_j |J_m(L_j;q)|^2 .
\]
For hyperbolic factors we use \eqref{top}. For either trefoil, $|[m]J_m|\sim\sqrt2\,r^{3/2}/(4\pi)$ by \cite[proof of Lemma~8.2, after (51)]{KMW}, and $[m]\to1/2$. The unknot contributes the factor one. Hence, after multiplication by $2\pi/r$, the logarithms of the upper and lower bounds have the same limit.

We may omit trivial summands. For $d\ge2$, $E_K$ is then obtained by gluing the exteriors $E_{L_j}$ to the composing space, the product of a circle and a disk with $d$ holes, along incompressible tori. The composing space has zero simplicial volume, so additivity \cite[Prop.~13.2.1 and Thm.~13.2.3]{Gromov} gives $V(E_K)=\sum_jV(E_{L_j})$. This completes the proof of Theorem~\ref{B}.

When all summands are hyperbolic, we can also compute the limit of $Q_r(K)/|W_m(K)|^2$.

\begin{cor}\label{sums}
If $K=L_1\#\cdots\#L_d$ is a sum of $d\ge2$ hyperbolic twist knots, then
\[
 \lim_{r\to\infty}\frac{Q_r(K)}{|W_m(K)|^2}
 =\sum_{c\ge0}(2c+1)^{2-2d}=(1-2^{2-2d})\zeta(2d-2).
\]
\end{cor}
\begin{proof}
By multiplicativity,
\[
 \frac{|W_{m-c}(K)|}{|W_m(K)|}
 =\left(\frac{\sin(\pi/(2R))}{\sin(\pi(c+1/2)/R)}\right)^{d-1}
 \prod_{j=1}^d |f_{r,L_j}(c)|.
\]
For fixed $c$ this tends to $(2c+1)^{1-d}$. For $c\le R/2$ it is bounded by $C(c+1)^{1-d}$, and for $c>R/2$ the sine ratio is bounded while the profiles are exponentially small. Squaring and applying dominated convergence on the first range proves the limit, and removing the even terms from $\zeta(2d-2)$ gives its value.
\end{proof}

\section{Gluing along a torus}\label{sec:glue}
We keep the marking \eqref{marking}. In this section $s,t$ are integer offsets from the highest color, and $x_s$ is the midpoint from Section~\ref{sec:fig}. We use the inner product
\[
 \langle u,v\rangle_r=r^{-1/2}\sum_{s=0}^{m-1}\bar u_s v_s
\]
and the matrices
\[
 S=\begin{pmatrix}0&-1\\1&0\end{pmatrix},\qquad
 T=\begin{pmatrix}1&1\\0&1\end{pmatrix}.
\]

\subsection{The pairing at finite level}
The boundary of a tubular neighborhood has the oriented basis $(\mu,\lambda)$, while the boundary of the exterior carries the opposite orientation. In the basis $(-\mu,\lambda)$ of the latter, $T$ fixes $-\mu$ and sends $\lambda$ to $\lambda-\mu$. Let $j_i$ identify the standard oriented torus with $\partial E_{L_i}$ by the ordered basis $(-\mu_i,\lambda_i)$. Then
\[
 [j_2^{-1}\psi j_1]=\iota[\psi]_{\rm surg}\iota=g\iota.
\]
Reflection to the mirror is represented by $\iota$ in these coordinates. Thus the orientation-preserving factor acting after reflection in \cite[Prop.~5.2]{KMW} is $g$. In particular, $g=T^n$ corresponds to $\mu_1\mapsto-\mu_2$ and $\lambda_1\mapsto\lambda_2-n\mu_2$ in surgery coordinates.

Order the basis of the torus space as $m,m-1,\ldots,1$. By \cite[Prop.~5.1]{KMW} the projective representation $\rho_r$ is given on the generators, up to scalars of modulus one, by
\begin{equation}\label{ST}
 (\rho_r(T)v)_s=e^{\pi i x_s^2}v_s,\qquad
 (\rho_r(S)v)_s=\frac2{\sqrt r}\sum_{t=0}^{m-1}\cos(2\pi x_s x_t)v_t.
\end{equation}
To check this, note that for $j=m-s=r/2-\sqrt r x_s$ and $k=m-t$ we have
\begin{align*}
 (-e^{\pi i/r})^{j^2-1}
 &=(-1)^{m-1} e^{\pi i(r/4-1/2-1/r)}e^{\pi i x_s^2},\\
 (-1)^{j+k}\sin(2\pi jk/r)&=(-1)^{m+1}\cos(2\pi x_s x_t).
\end{align*}
Both operators are unitary for $\langle\, ,\,\rangle_r$. By \eqref{dky}, the skein coefficients of \cite[(17)]{KMW} satisfy
\[
 \frac{2\sin(2\pi/r)}{\sqrt r}(-1)^s[m-s]J_{m-s}(K;q)
 =W_m(K) f_{r,K}(s).
\]
Thus the gluing formula \cite[Prop.~5.2]{KMW} gives
\begin{equation}\label{pair}
 \TV_r(M_\psi)=r\,|W_m(L_1) W_m(L_2)|^2
 \left|\left\langle f_{r,L_2},\rho_r(g)\overline{f_{r,L_1}}\right\rangle_r\right|^2.
\end{equation}
Here $\iota$ accounts for the complex conjugate of the first vector. The torus pairing is the plain sum, which is $\sqrt r$ times $\langle\,,\,\rangle_r$, and this gives the factor $r$. The scalar ambiguity in $\rho_r(g)$ has modulus one and does not affect \eqref{pair}.

For $z\in\HH$ we define the periodized samples
\[
 \Theta_{r,z}(x)=\sum_{k\in\Z}(-1)^k e^{\pi iz(x+k\sqrt r)^2},\qquad
 h_z=(\Theta_{r,z}(x_s))_{0\le s<m}.
\]
\begin{lem}\label{theta}
With the normalizations in \eqref{ST},
\begin{equation}\label{actions}
 \rho_r(T)h_z=h_{z+1},\qquad
 \rho_r(S)h_z=(-iz)^{-1/2}h_{-1/z}.
\end{equation}
For every $g$ we have $\rho_r(g)h_z=\gamma h_{gz}$ with $|\gamma|=|cz+d|^{-1/2}$. For fixed $z$, $\Theta_{r,z}(x_s)=G_z(x_s)+O_z(e^{-\epsilon r})$ uniformly in $0\le s<m$.
\end{lem}
\begin{proof}
At a node, $(x_s+k\sqrt r)^2-x_s^2=2ks+k+rk^2$ is an even integer, which proves the first identity. The function $\Theta_{r,z}$ is even, changes sign under translation by $\sqrt r$, and vanishes at $\sqrt r/2$. Hence the cosine sum equals
\[
 \frac1{\sqrt r}\sum_{t=-m}^{m}
       e^{-2\pi i x_s x_t} \Theta_{r,z}(x_t).
\]
Here the term $t=m$ vanishes. Since $e^{-2\pi i x_s k\sqrt r}=(-1)^k$, unfolding the periodization and applying Poisson summation, we get
\begin{align*}
 (\rho_r(S)h_z)_s
 &=\frac1{\sqrt r}\sum_{t\in\Z} e^{-2\pi i x_s x_t}G_z(x_t)\\
 &=\sum_{k\in\Z}(-1)^k\widehat G_z(x_s+k\sqrt r)
 =(-iz)^{-1/2}\Theta_{r,-1/z}(x_s).
\end{align*}
Here we used $\widehat G_z(u)=(-iz)^{-1/2}G_{-1/z}(u)$, with the square root positive on the positive imaginary axis. Writing $g$ as a word in $S$ and $T$ and using the cocycle relation for $cz+d$, we get $|\gamma|=|cz+d|^{-1/2}$. Finally, for $0<x_s<\sqrt r/2$ and $k\ne0$ we have $|x_s+k\sqrt r|\ge\sqrt r/2$, which gives the last assertion.
\end{proof}

\subsection{Fixed gluings}
Let $L_1$ be hyperbolic, and put $\tau_j=\tau_{L_j}$ whenever $L_j$ is hyperbolic. If $L_2$ is a trefoil, $\tau_2$ denotes the real parameter of its limiting phase. It is $-6$ for the right-handed trefoil of \cite[\S8]{KMW} and $6$ for its mirror. Put $w=-\overline{\tau_1}$, $u=\overline{\tau_2}$, $z=gw$, and
\begin{equation}\label{Dden}
 P=|cw+d|,\qquad D_g=|aw+b-u(cw+d)|=P|z-u|.
\end{equation}
\begin{proof}[Proof of Theorem~\ref{C}]
Suppose first that both knots are hyperbolic. By \eqref{midpoint} and Lemma~\ref{theta},
\[
 \|f_{r,L_2}-h_{\tau_2}\|_r+
 \|\overline{f_{r,L_1}}-h_w\|_r=O(r^{-1}).
\]
All four vectors have bounded norm and $\rho_r(g)$ is unitary, so replacing $f_{r,L_2}$ and $\overline{f_{r,L_1}}$ by $h_{\tau_2}$ and $h_w$ changes the pairing in \eqref{pair} by $O(r^{-1})$, uniformly in $g$. By \eqref{actions} the new pairing is $\gamma\langle h_{\tau_2},h_z\rangle_r$ with $|\gamma|=P^{-1/2}$, and for fixed $g$ the midpoint rule gives
\[
 \left\langle h_{\tau_2},h_z\right\rangle_r
 =\int_0^\infty e^{\pi i(z-u)x^2}\dd x+O(r^{-1})
 =\frac1{2\sqrt{-i(z-u)}}+O(r^{-1}).
\]
Here the square root has positive real part. The squared modulus of the pairing in \eqref{pair} is therefore
\[
 \frac{1}{4P|z-u|}+O(r^{-1})=\frac{1}{4D_g}+O(r^{-1}).
\]
Dividing by the squared norms computed in Section~\ref{sec:fig}, we obtain
\begin{equation}\label{explicitratio}
 \frac{\TV_r(M_\psi)}{Q_r(L_1)Q_r(L_2)}
 =\frac{2\sqrt{\Im\tau_1\Im\tau_2}}{D_g}+O(r^{-1}).
\end{equation}
By the distance formula in the upper half-plane,
\[
 \cosh\!\left(\frac{d_{\HH}(z,\tau_2)}2\right)
 =\frac{|z-\bar\tau_2|}{2\sqrt{\Im z\,\Im\tau_2}}
 =\frac{D_g}{2\sqrt{\Im\tau_1\,\Im\tau_2}},
\]
where we used $\Im z=\Im w/P^2$. This proves \eqref{ratio}, and the limit is positive.

Suppose now that $L_2$ is a trefoil. At $n=2$, \eqref{habiro} gives $J_2(K_1;q)=q+q^3-q^4$, while the reduced polynomial of the right-handed trefoil in \cite[(41)]{KMW} is $q^{-1}+q^{-3}-q^{-4}$. So $K_1$ is the mirror of that trefoil, and $\tau_2=6$ for $K_1$. By \cite[Lemma~8.2]{KMW}, the trefoil states are uniformly bounded and $F_{r,L_2}(x)\to G_{\tau_2}(x)$ for each fixed $x$. In particular
\[
 \|f_{r,L_2}\|_r=O(r^{1/4}),\qquad
 |W_m(L_2)|\sim\frac{2\sin(2\pi/r)}{\sqrt r}\,
                 \frac{\sqrt2\,r^{3/2}}{4\pi}\longrightarrow\sqrt2 .
\]
Replacing $\overline{f_{r,L_1}}$ by $h_w$ now changes the pairing by $O(r^{1/4}\cdot r^{-1})=O(r^{-3/4})$. For fixed $g$ we have $\Im z>0$, so the midpoint step functions of $G_z$ have a common integrable Gaussian majorant, and dominated convergence gives the same integral as before, now with real $u=\tau_2$. Hence
\[
 \TV_r(M_\psi)\sim\frac{r\,|W_m(L_1)W_m(L_2)|^2}{4D_g}.
\]
For a trefoil, \cite[Prop.~5.5]{CY} and \cite[Thm.~2.9]{DKY} give
$Q_r(L_2)=\lfloor(r-2)/3\rfloor+1\sim r/3$.
Since $|W_m(L_2)|^2\to2$, division by the two exterior invariants, using \eqref{TVK} for $L_1$, gives
\[
 \frac{\TV_r(M_\psi)}{Q_r(L_1)Q_r(L_2)}
 \sim \frac{3\sqrt{2\Im\tau_1}}{D_g\sqrt r}.
\]
The case where $L_1$ is the trefoil follows by using the inverse gluing map. In all cases the leading term is nonzero, so Theorems~\ref{A} and~\ref{B} give the first equality in \eqref{additive}. The boundary tori are incompressible because the knots are nontrivial, and additivity \cite[Thm.~13.2.3]{Gromov} gives the second.
\end{proof}

For a hyperbolic twist knot $K$ consider the self-gluings
\[
 M_n=E_K\cup_{\iota T^n}E_K,\qquad n=-1,0,1,
\]
where the matrices refer to the surgery bases of \eqref{marking}, and set
\[
 b_n=\lim_{r\to\infty}\left(\frac{\TV_r(M_0)}{\TV_r(M_n)}\right)^2,
 \qquad A_0=\frac{b_1+b_{-1}-2}{2}.
\]
\begin{cor}\label{recover}
The limits exist, $A_0>0$, and $\tau_K=x+iy$ is given by
\[
 x=\frac{b_{-1}-b_1}{8A_0},\qquad y=\sqrt{\frac1{4A_0}-x^2}.
\]
\end{cor}
\begin{proof}
For $M_n$ the main term in \eqref{explicitratio} is $2y/|n-2\bar\tau_K|$, so $b_n=((n-2x)^2+4y^2)/(4(x^2+y^2))$. The second difference gives $A_0=1/(4(x^2+y^2))$, the first difference gives $x$, and $y>0$ because $\tau_K\in\HH$.
\end{proof}

\subsection{Gaussian approximation for varying gluings}\label{sec:moving}
Fix $\tau_1,\tau_2\in\HH$ and put $y_j=\Im\tau_j$. For $g\in SL_2(\Z)$ use
$w=-\overline{\tau_1}$, $u=\overline{\tau_2}$, $z=gw$ and the quantities $P,D_g$ in \eqref{Dden}.
The theta series for the pairing is
\begin{equation}\label{gluingTheta}
 \Theta_r(g)=\sum_{k,l\in\Z}(-1)^{k+l}e^{\pi i r Q_g(k,l)},\qquad
 Q_g(k,l)=zk^2-\frac{(zk-l)^2}{z-u}.
\end{equation}
For nonzero torus states $v_1,v_2\in\C^m$ define
\[
 \mathcal P_r(v_1,v_2;g)=
 \frac{|\langle v_2,\rho_r(g)\overline{v_1}\rangle_r|^2}
      {\|v_1\|_r^2\|v_2\|_r^2}.
\]
The constants in this subsection may depend on $\tau_1$ and $\tau_2$.

\begin{thm}\label{moving}
Let $v_{1,r},v_{2,r}\in\C^m$ satisfy
\[
 \delta_r=\sum_{j=1}^2
 \big\|v_{j,r}-(G_{\tau_j}(x_s))_{0\le s<m}\big\|_r=o(1).
\]
For every fixed $C>0$, uniformly for $\|g\|\le C\sqrt r$, we have
$|\Theta_r(g)|\asymp_C 1$ and, for some $\lambda>0$,
\begin{equation}\label{pairerror}
 \mathcal P_r(v_{1,r},v_{2,r};g)
 =\frac{2\sqrt{y_1y_2}}{D_g}|\Theta_r(g)|^2
 +O_C\!\left(\frac{\delta_r+e^{-\lambda r}}{\sqrt{\|g\|}}+\delta_r^2\right).
\end{equation}
If $\delta_r=o(r^{-1/4})$, then
\[
 \begin{aligned}
 \mathcal P_r(v_{1,r},v_{2,r};g)&\asymp_C\|g\|^{-1}
     &&(\|g\|\le C\sqrt r),\\
 \mathcal P_r(v_{1,r},v_{2,r};g)&\sim 2\sqrt{y_1y_2}/D_g
     &&(\|g\|=o(\sqrt r)).
 \end{aligned}
\]
If $\delta_r=O(r^{-1})$, the relative error in \eqref{pairerror} is $O_C(r^{-3/4})$.
\end{thm}

\begin{proof}
We first show that $D_g\asymp\|g\|$. The upper bound is clear from \eqref{Dden}. Conversely,
\[
 P\le D_g/|\Im u|,\qquad |aw+b|=P|z|\le D_g+P|u|.
\]
Since $\Im w>0$, the real linear map $(s,t)\mapsto sw+t$ is invertible, so these estimates bound both rows of $g$ by a multiple of $D_g$.

Put $Y=\Im z$ and $H=\Im\tau_2$. By \eqref{gluingTheta},
\[
 \Im Q_g(k,l)=\frac{Y|uk-l|^2+H|zk-l|^2}{|z-u|^2},\qquad
 \det(\Im Q_g)=\frac{YH}{|z-u|^2}=\frac{\Im w\, H}{D_g^2}.
\]
Indeed, the numerator is the quadratic form with matrix
\[
 \begin{pmatrix}
 Y|u|^2+H|z|^2&-Y\Re u-H\Re z\\
 -Y\Re u-H\Re z&Y+H
 \end{pmatrix}
\]
whose determinant is $YH|z-u|^2$. In particular $\Im Q_g$ is positive definite, so the series \eqref{gluingTheta} converges absolutely. Since $Y=\Im w/P^2$ and $\Im u<0$, we obtain
\[
 \Im Q_g(k,l)\ge\frac{\Im w\,|uk-l|^2}{D_g^2}
 \ge c_1\frac{k^2+l^2}{D_g^2}
\]
for some $c_1>0$ depending only on $\tau_1,\tau_2$. Consequently $\Theta_r(g)=1+o(1)$ when $\|g\|=o(\sqrt r)$.

We now compute $\langle h_{\tau_2},h_z\rangle_r$ by unfolding the first factor. The product of the two periodized functions is even and periodic with period $\sqrt r$, and its value at $x_m=\sqrt r/2$ vanishes. Thus
\[
 \langle h_{\tau_2},h_z\rangle_r
 =\frac1{2\sqrt r}\sum_{s\in\Z} e^{-\pi i u x_s^2}
             \sum_{k\in\Z}(-1)^k e^{\pi iz(x_s+k\sqrt r)^2}.
\]
Gaussian decay makes this double sum absolutely convergent. For fixed $k$, the Fourier transform of the product of the two Gaussians at $l\sqrt r$ is
\begin{align*}
 &\int_\R e^{\pi i((z-u)x^2+2\sqrt r(zk-l)x+rzk^2)}\dd x\\
 &\hspace{15mm}=\frac1{\sqrt{-i(z-u)}}
 \exp\!\left(\pi i r\left(zk^2-\frac{(zk-l)^2}{z-u}\right)\right).
\end{align*}
The Gaussian integral formula extends to complex linear coefficients by analytic continuation. Poisson summation in $s$ introduces the sign $(-1)^l$, and we get
\[
 \langle h_{\tau_2},h_z\rangle_r
 =\frac{\Theta_r(g)}{2\sqrt{-i(z-u)}}.
\]
Since $\overline{h_{\tau_1}}=h_w$, Lemma~\ref{theta} gives the exact identity
\begin{equation}\label{periodpair}
 \big|\langle h_{\tau_2},\rho_r(g)\overline{h_{\tau_1}}\rangle_r\big|
 =\frac{|\Theta_r(g)|}{2\sqrt{D_g}}.
\end{equation}

Now let $\|g\|\le C\sqrt r$. Set $B(v)=r\Im Q_g(v)$ for $v=(k,l)$, and let $\det B$ be the determinant of the corresponding symmetric matrix. Then
\[
 B(v)\ge\epsilon_C |v|^2,\qquad
 L=\tfrac12\sqrt{\det B}=\frac{r\sqrt{\Im w\,H}}{2D_g}\ge c_C\sqrt r
\]
with $\epsilon_C,c_C>0$. If two independent lattice vectors $v_1,v_2$ both had $B(v_j)<L$, the area of the parallelogram they span, measured in the metric $B$, would satisfy
\[
 2L\le\sqrt{\det B}\,|\det(v_1,v_2)|
 \le\sqrt{B(v_1)B(v_2)}<L .
\]
Thus all lattice vectors with $B(v)<L$ lie on one line through the origin. If the origin is the only such vector, we take any lattice line through it. The terms off this line contribute at most
\[
 e^{-\pi L/2}\sum_{v\in\Z^2} e^{-\pi\epsilon_C |v|^2/2}.
\]
Let $v_0=(k_0,l_0)$ generate the lattice points on this line, and put $\epsilon=(-1)^{k_0+l_0}$ and $q_0=e^{\pi i r Q_g(v_0)}$. Since $|q_0|\le\rho=e^{-\pi\epsilon_C}<1$, the Jacobi triple product \cite[(20.5.9)]{DLMF} gives
\begin{align*}
 \left|\sum_{j\in\Z}\epsilon^j q_0^{j^2}\right|
 &=\left|\prod_{j\ge1}(1-q_0^{2j})(1+\epsilon q_0^{2j-1})^2\right|\\
 &\ge\prod_{j\ge1}(1-\rho^{2j})(1-\rho^{2j-1})^2>0 .
\end{align*}
The contribution off the line is $O_C(e^{-c\sqrt r})$ for some $c>0$, whereas the product has a positive lower bound depending only on $\rho$. The Gaussian bound $B(v)\ge\epsilon_C|v|^2$ gives the upper bound. Hence $|\Theta_r(g)|\asymp_C 1$.

For a fixed $\tau\in\HH$ let $p_\tau=(G_\tau(x_s))_{0\le s<m}$ and put $y=\Im\tau$. By Lemma~\ref{theta}, $\|h_\tau-p_\tau\|_r$ is exponentially small. Reflection about the origin and Poisson summation give, for some $\lambda>0$,
\begin{align*}
 \|p_\tau\|_r^2
 &=\frac{1}{2\sqrt r}\sum_{s\in\Z}e^{-2\pi y(s+1/2)^2/r}
   +O(e^{-\lambda r})\\
 &=\frac{1}{2\sqrt{2y}}\sum_{\ell\in\Z}(-1)^\ell
       e^{-\pi r\ell^2/(2y)}+O(e^{-\lambda r})
 =\frac{1}{2\sqrt{2y}}+O(e^{-\lambda r}).
\end{align*}
The same estimate holds for $\|h_\tau\|_r^2$. We choose $\lambda$ small enough for both parameters. Since $\delta_r=o(1)$, the norms of $v_{j,r}$ and $h_{\tau_j}$ are bounded away from zero. For any two nonzero vectors $v,h$,
\[
 \left\|\frac{v}{\|v\|_r}-\frac{h}{\|h\|_r}\right\|_r
 \le \frac{2\|v-h\|_r}{\|h\|_r}.
\]
Unitarity and Cauchy--Schwarz therefore give
\begin{equation}\label{uniterror}
 \left|\sqrt{\mathcal P_r(v_{1,r},v_{2,r};g)}
      -\sqrt{\mathcal P_r(h_{\tau_1},h_{\tau_2};g)}\right|
 \le C_0(\delta_r+e^{-\lambda r})
\end{equation}
for every $g$. By \eqref{periodpair} and the norm estimates,
\[
 \sqrt{\mathcal P_r(h_{\tau_1},h_{\tau_2};g)}
 =\left(\frac{2\sqrt{y_1y_2}}{D_g}\right)^{1/2}|\Theta_r(g)|
   \bigl(1+O(e^{-\lambda r})\bigr).
\]
For $\|g\|\le C\sqrt r$ the right side is comparable to $\|g\|^{-1/2}$. Squaring yields \eqref{pairerror}, with relative error
\[
 O_C\!\left(\sqrt{\|g\|}\,(\delta_r+e^{-\lambda r})+\|g\|\delta_r^2\right).
\]
This is $o(1)$ if $\delta_r=o(r^{-1/4})$ and $O_C(r^{-3/4})$ if $\delta_r=O(r^{-1})$. For $\|g\|=o(\sqrt r)$ the factor $|\Theta_r(g)|^2$ tends to one.
\end{proof}

To apply Theorem~\ref{moving} to the step profiles of \cite[Thm.~6.3(b)]{KMW}, let $F_{j,r}$ take the value $v_{j,r}(s)$ on $I_s$ and vanish beyond the last interval. The midpoint estimate in Section~\ref{sec:fig} gives
\[
 \delta_r\le\sum_{j=1}^2\|F_{j,r}-G_{\tau_j}\|_{L^2(\R_+)}+O(r^{-1/2}).
\]
Thus $L^2$ errors of order $o(r^{-1/4})$ suffice for the two asymptotic estimates of Theorem~\ref{moving}.

\subsection{Sharpness of the square-root scale}\label{sec:sharp}
Let $L_1=K$ be a hyperbolic twist knot and $L_2=\bar K$. For $g=T^n$ the real parts of the cusp parameters cancel in \eqref{Dden}, so that
\[
 D_{T^n}=|n+2iy|,\qquad \sech(d_{T^n}/2)=\frac{2y}{|n+2iy|},
 \qquad y=\Im\tau_K.
\]

\begin{prop}\label{prop:sharp}
Let $j$ tend to infinity through odd positive integers. At $r=j^2$ one has
\[
 \mathcal R_{j^2}(T^j)
 \sim \frac{2y}{|j+2iy|}
      \left(\sum_{\ell\in\Z} e^{-2\pi y\ell^2}\right)^2.
\]
For every fixed integer $a\ge1$, put $n=j^{a+1}$. Then
\[
 \mathcal R_{j^{2a+1}}(T^n)\sim j^{-a},\qquad
 \mathcal R_{2j^{2a+1}+1}(T^n)=O_{K,a}\bigl(j^{-4a-2}\bigr).
\]
\end{prop}

\begin{proof}
By \eqref{dky} and \eqref{pair},
$\mathcal R_r(g)=\mathcal P_r(f_{r,K},f_{r,\bar K};g)$.
Since $f_{r,\bar K}=\overline{f_{r,K}}$, the diagonal action of $T^n$ in \eqref{ST} gives
\[
 \sqrt{\mathcal R_r(T^n)}
 =\frac{\big|\sum_{s=0}^{m-1}e^{\pi i n x_s^2}|f_{r,K}(s)|^2\big|}
        {\sum_{s=0}^{m-1}|f_{r,K}(s)|^2}.
\]
By \eqref{midpoint}, Lemma~\ref{theta} and \eqref{uniterror}, replacing both states by their Gaussian samples changes this expression by $O_K(r^{-1})$ uniformly in $n$. Reflecting the sums at zero doubles both, and the Gaussian tails are exponentially small. Hence
\[
 \sqrt{\mathcal R_r(T^n)}
 =\frac{\left|\sum_{s\in\Z}e^{-\pi(2y-in)(s+1/2)^2/r}\right|}
        {\sum_{s\in\Z}e^{-2\pi y(s+1/2)^2/r}}
   +O_K(r^{-1}).
\]
The quotient is at most one. Poisson summation on the half-integer lattice gives the denominator as $\sqrt{r/(2y)}\,(1+O_K(e^{-\lambda r}))$ for some $\lambda>0$. Applying the same formula to the numerator yields
\begin{equation}\label{eq:sharp-one}
 \sqrt{\mathcal R_r(T^n)}
 =\sqrt{\frac{2y}{|n+2iy|}}\,
 \left|\sum_{\ell\in\Z}(-1)^\ell
       e^{-\pi i r\ell^2/(n+2iy)}\right|+O_K(r^{-1}).
\end{equation}

For $r=\nu n+e$ with $\nu$ a positive integer and $e\in\{0,1\}$, put
\[
 \alpha=\frac{2y\nu+ie}{n+2iy},\qquad
 \frac{ir}{n+2iy}=i\nu+\alpha.
\]
Since $\Re\alpha>0$ and $\ell^2\equiv\ell\pmod 2$, the series in \eqref{eq:sharp-one} becomes
\[
 \sum_{\ell\in\Z}(-1)^{(\nu+1)\ell}e^{-\pi\alpha\ell^2}.
\]
For $\nu=n=j$ and $e=0$ the signs are positive and $\alpha\to2y$. Dominated convergence gives the first assertion because $r^{-1}=j^{-2}=o(j^{-1/2})$.

Now take $n=j^{a+1}$. For $\nu=j^a$ and $e=0$, we have $\Re(1/\alpha)=n/(2y\nu)=j/(2y)$. A second Poisson summation gives
\[
 \sum_{\ell\in\Z}e^{-\pi\alpha\ell^2}
 =\alpha^{-1/2}\sum_{k\in\Z}e^{-\pi k^2/\alpha}
 =\alpha^{-1/2}\bigl(1+O_K(e^{-c j})\bigr)
\]
for some $c>0$. Since $|\alpha|=2y\nu/|n+2iy|$, the main term in \eqref{eq:sharp-one} is asymptotic to $\nu^{-1/2}$. Thus $\mathcal R_r(T^n)\sim j^{-a}$.

For $\nu=2j^a$ and $e=1$ the signs alternate. In this case
\[
 \Re(1/\alpha)=\frac{2y\nu n+2y}{4y^2\nu^2+1}\asymp_K j,\qquad
 \sum_{\ell\in\Z}(-1)^\ell e^{-\pi\alpha\ell^2}
 =\alpha^{-1/2}\sum_{k\in\Z}e^{-\pi(k+1/2)^2/\alpha}.
\]
The half-integer shift makes the last sum $O_K(e^{-c'j})$ for some $c'>0$. Since $|\alpha|\,|n+2iy|\asymp_K\nu$, equation~\eqref{eq:sharp-one} gives
\[
 \sqrt{\mathcal R_r(T^n)}
 =O_K\bigl(\nu^{-1/2}e^{-c'j}+r^{-1}\bigr)
 =O_{K,a}(r^{-1}).
\]
Squaring proves the stated bound.
\end{proof}

\begin{proof}[Proof of Theorem~\ref{D}]
For two hyperbolic twist knots, \eqref{dky} and \eqref{pair} identify $\mathcal R_r(g)$ with $\mathcal P_r(f_{r,L_1},f_{r,L_2};g)$. By \eqref{midpoint}, $\delta_r=O(r^{-1})$. Theorem~\ref{moving} and the distance formula in the proof of Theorem~\ref{C} therefore give
\[
 \mathcal R_r(g)=\sech(d_g/2)\,|\Theta_r(g)|^2
 \bigl(1+O_C(r^{-3/4})\bigr)
 \qquad(\|g\|\le C\sqrt r).
\]
Here $\sech(d_g/2)=2\sqrt{\Im\tau_1\Im\tau_2}/D_g\asymp\|g\|^{-1}$. The uniform bounds for $|\Theta_r(g)|$ give the two-sided estimate, and $\Theta_r(g)\to1$ for $\|g\|=o(\sqrt r)$.

For $L_1=K$ and $L_2=\bar K$, the first formula in Proposition~\ref{prop:sharp} gives the limit at $r=j^2$. Given $\epsilon>0$, choose an integer $a\ge1$ with $1/(4a+2)<\epsilon$. Set $n=j^{a+1}$ and take
\[
 r_1=j^{2a+1},\qquad r_2=2j^{2a+1}+1
\]
with $j$ odd. Both levels are odd, and $n\asymp r_i^{1/2+1/(4a+2)}$ for $i=1,2$. Proposition~\ref{prop:sharp} gives
\[
 n\mathcal R_{r_1}(T^n)\sim j,\qquad
 n\mathcal R_{r_2}(T^n)=O_{K,a}(j^{-3a-1}).
\]
These are the two required sequences.
\end{proof}

For any two hyperbolic twist knots $L_1,L_2$ and any sequence $(g_r)$ with $\|g_r\|=O(\sqrt r)$, Theorem~\ref{D} gives $\log\mathcal R_r(g_r)=O(\log r)$. Combining this with Theorem~\ref{B} yields
\[
 \lim_{r\to\infty}\frac{2\pi}{r}\log\TV_r(M_{\iota g_r})
 =V(E_{L_1})+V(E_{L_2}).
\]

\end{document}